\documentclass{amsart}
\allowdisplaybreaks
\usepackage{latexsym, amsfonts, amsthm, amsmath, amssymb, amscd, epsfig, amsrefs}
\usepackage{color}
\let\SGLring\r
\usepackage{mathrsfs}
\usepackage{amssymb}
\allowdisplaybreaks[1]
\usepackage{esint}
\usepackage{url}
\newtheorem{lemma}{Lemma}[section]
\newtheorem{Add in proof}{Add in proof}[section]
\newtheorem{prop}{Proposition}[section]
\newtheorem{defn}{Definition}
\newtheorem{remark}{Remark}
\newtheorem{theorem}{Theorem}
\numberwithin{equation}{section}

\newcommand{\R}{\ensuremath{\mathbb{R}}}

\def\intave#1{-\kern-10.7pt\int_{#1}}
\def\<{\langle}   \def\>{\rangle}
\def\({\Big(}    \def\){\Big)}

\def\limsup{\operatornamewithlimits{limsup}}

\DeclareMathOperator{\curl}{curl}
\DeclareMathOperator{\tr}{tr}

\def \r {\Big}

\def \r {\Big}

\let\div\relax \DeclareMathOperator{\div}{div}

\title{Maximal Strong Solutions to the Stochastic Penalized
Ericksen-Leslie System in Bounded Domains}
\numberwithin{equation}{section}
\author{Jia Wu}
\address{Jia Wu, Department of Mathematics, The University of Queensland Brisbane, QLD 4072, Australia}
\email{\textcolor{black}{jia.wu@uq.edu.au}}
\author{Zhewen Feng}
\address{Zhewen Feng, Department of Mathematics, The University of Queensland
	Brisbane, QLD 4072, Australia}
\email{z.feng@uq.edu.au}
\newcommand{\SGLnorm}[2]{\lVert #1\rVert_{#2}}
\newcommand{\SGLpair}[2]{\langle #1,#2\rangle}
\newcommand{\SGLdiff}{\,\mathrm d}
\newcommand{\SGLdualembed}{\textcolor{black}{\mathcal E_R}}
\newcommand{\SGLproofstep}[2]{%
  \par\medskip\noindent\textcolor{black}{\textit{Step #1. #2.}}\enspace\ignorespaces}
\newcommand{\SGLWpp}{\textcolor{black}{W_{pp}}}
\newcommand{\SGLWblock}[2]{\textcolor{black}{(W_{pp})^{#1\,#2}}}
\newcommand{\SGLWcomp}[4]{\textcolor{black}{(W_{pp})^{#1\,#2}_{#3\,#4}}}

\begin{document}
\begin{abstract}
We study a three-dimensional stochastic penalized Ericksen--Leslie
system with Ericksen elastic stress, no-slip velocity and homogeneous
Neumann director data in a smooth bounded domain. The elastic density
is smooth, quadratic and uniformly convex in the director gradient,
and includes a four-constant coercive Oseen--Frank extension. For each
fixed penalization parameter we construct the unique maximal pathwise
strong solution on the prescribed stochastic basis
{\color{black}by developing a weighted G{\SGLring{a}}rding scheme
that yields the key third-order boundary estimate.}
{\color{black}At any almost surely finite stopping time $\theta$,
local strong solutions exist for $\mathcal F_\theta$-measurable initial
data. If the maximal lifetime is finite, the $H^1\times H^2$ norm
is almost surely unbounded before that time.}
\end{abstract}
\makeatletter
\@namedef{subjclassname@2020}{%
  \textup{2020} Mathematics Subject Classification}
\makeatother


\maketitle
\pagestyle{myheadings}
\markboth{Wu and Feng}{Strong solutions for the penalized system}
\begingroup
\allowdisplaybreaks
\section{Introduction}
Nematic liquid crystals combine the flow of a fluid with a preferred
molecular orientation, and changes in the orientation interact with the
motion of the fluid. The orientation is represented by a director field
$u:U\to S^2$, where $S^2$ is the unit sphere in $\mathbb R^3$.
The elastic energy depends on the director and its spatial gradient.
One coercive form of the Oseen--Frank density is used by
Hong--Xin~\cite{HX} and
Hong--Li--Xin~\cite{HLX}; with our normalization, it is
\begin{equation}\label{1.5}
\textcolor{black}{W(u,\nabla u)=
\tfrac a2|\nabla u|^2+
\tfrac{k_1-a}2(\div u)^2+
\tfrac{k_2-a}2(u\!\cdot\!\curl u)^2+
\tfrac{k_3-a}2|u\!\times\!\curl u|^2.}
\end{equation}
where $k_1,k_2,k_3>0$ and $a=\min\{k_1,k_2,k_3\}$.
The coefficients describe splay, twist and bend, respectively
\cites{DP93,Ste}.
{\color{black}We study the system for any fixed smooth
quadratic density that is uniformly coercive in the gradient for all
director values in $\mathbb R^3${\color{black}, of the form}}
\begin{equation}\label{eq:density-class}
W(u,p)=A_{ij}^{\alpha\beta}(u)
                         p_\alpha^i p_\beta^j,
\qquad
A_{ij}^{\alpha\beta}=A_{ji}^{\beta\alpha},
\end{equation}
where $p_{ij}=\partial_j u^i$. The coefficient tensor $A=(A_{ij}^{\alpha\beta})$
is smooth, and there is a constant $\lambda>0$ such that
\begin{equation}\label{eq:density-ellipticity}
\big(A_{ij}^{\alpha\beta}(u)+A_{ji}^{\beta\alpha}(u)\big)
\xi_\alpha^i\xi_\beta^j
\ge\lambda|\xi|^2
\qquad(u\in\mathbb R^3,\ \xi\in\mathbb R^{3\times3}).
\end{equation}
{\color{black}See \cite{SELE} for a four-constant example.}

{\color{black}The Ericksen--Leslie model considered here
couples the incompressible Navier--Stokes equations to the transported
$L^2$-gradient flow of the elastic energy with density $W$ and
constraint $|u|=1$ \cites{Eri,Le,Ste}.
Lin and Liu~\cite{LL95} introduced
a Ginzburg--Landau approximation for the simplified Ericksen--Leslie
system. Following their approach, we allow the director to take values
in $\mathbb R^3$ and penalize deviations from unit length. The density
therefore needs to remain coercive for all director values, as in
\eqref{eq:density-class}--\eqref{eq:density-ellipticity}.}
{\color{black}We add It\^o noise to the velocity equation and
rotational Stratonovich noise to the director equation to obtain the
stochastic system below:}
\begin{align}
&dv=\Big[-(v\cdot\nabla)v+\nabla P+\Delta v
-\nabla_j\big(\nabla u^k W_{p_j^k}(u,\nabla u)\big)\Big]\,dt
+S(v)\,d\mathcal W_1(t),\label{1.1}\\*
&\nabla\cdot v=0,\label{1.2}\\*
&du=\big[-(v\cdot\nabla)u+H(u,\nabla u)\big]\,dt
  +(u\times h)\circ d\mathcal W_2(t).\label{1.3}
\end{align}
The equations hold for $(t,x)\in [0,T)\times U$, where
$U\subset\mathbb{R}^3$ is a bounded connected smooth domain. 
The nonlinear term $H(u,\nabla u)$ is defined by
\[
H(u,\nabla u)
= \nabla_\alpha W_{p_\alpha}(u,\nabla u)
  - W_{u}(u,\nabla u)
  + \frac{1}{\varepsilon^2}u(1-|u|^2).
\]
Here $v=(v_1,v_2,v_3)$ denotes the velocity field,
$u=(u_1,u_2,u_3)$ the director field, and $P$ the pressure.
{\color{black}The initial and boundary conditions are
\begin{align}
&(v(\cdot,0),u(\cdot,0)) = (v_0,u_0) \quad \text{in } U, \label{1.6}\\
&v = 0, \qquad \partial_\nu u = 0
    \quad \text{on } [0,T]\times\partial U, \label{1.7}
\end{align}
where $\nu$ is the unit outward normal and $\partial_\nu u=(\nabla u)\nu$.}

{\color{black}Let $(\Omega,\mathcal F,\mathbb P)$ be a complete
probability space with a filtration $(\mathcal F_t)_{t\ge0}$ satisfying
the usual conditions.}
Let $K=\mathcal K$ be a separable Hilbert space with orthonormal
basis $(e_i)$. For independent standard Brownian motions $(B_i)$,
define the coordinates of the $K$-cylindrical Wiener process by
\[
 \mathcal W_1(t)k=\sum_i (k,e_i)_K B_i(t)
 \quad\text{in }L^2(\Omega),\qquad k\in K,\quad t\ge0.
\]
The sum runs over the basis and converges by Parseval's identity.
The integrals against $\mathcal W_1$ use Hilbert--Schmidt integrands
and are defined by summing their stochastic coordinate integrals.
{\color{black}Let $\mathcal W_2$ be a real Wiener process on the same
filtered probability space, independent of $\mathcal W_1$.}
Both noises are Wiener processes relative to the prescribed filtration.
{\color{black}Write $\mathcal W=(\mathcal W_1,\mathcal W_2)$ for their
joint cylindrical Wiener process on $K_\oplus=K\oplus\mathbb R$.}

The stochastic term $(u\times h)\circ d\mathcal{W}_2$ in the equation for $u$
is interpreted in the Stratonovich sense. Following the standard convention
(see, e.g.,~\cites{BHR14,DHP21}), we can equivalently write it in Itô form as
\[
(u \times h)\circ d\mathcal{W}_2
= (u \times h)d\mathcal{W}_2
+ \frac{1}{2}(u \times h)\times hdt.
\]
Indeed the derivative of the linear map $g_2(u)=u\times h$ in
direction $w$ is $w\times h$. The $\mathcal W_2$ covariation has density
$Dg_2(u)g_2(u)$, and the finite variation terms have zero covariation.
One may check the identity against each smooth spatial test function
and then use the boundedness of multiplication by $h$ on $H^2(U)$.

To formulate the system rigorously, we first recall the functional framework
for the velocity field.
Let
\begin{align*}
\mathcal{V} &:= \{ v \in C_0^\infty(U;\mathbb{R}^3) : \nabla \!\cdot v = 0 \},\\
\mathbb{H} &:= \text{the closure of } \mathcal{V} \text{ in } L^2(U;\mathbb{R}^3),\\
\mathbb{V} &:= \text{the closure of } \mathcal{V} \text{ in } H_0^1(U;\mathbb{R}^3).
\end{align*}
These spaces provide the energy setting for the incompressible velocity
field that we use throughout the paper.

Let $\Pi:L^2(U;\mathbb R^3)\to\mathbb H$ be the Leray projection and set
\[
A=-\Pi\Delta,\qquad D(A)=H^2(U;\mathbb R^3)\cap\mathbb V,
\qquad B=I-\Delta_N.
\]
Here $\Delta_N$ is the componentwise Neumann Laplacian; the shift in $B$
retains the constant mode. Put
\[
H_N^j=\{u\in H^j(U;\mathbb R^3):\partial_\nu u=0\},\quad j=2,3,
\]
\[
\mathcal X=\mathbb V\times H_N^2,\quad
\mathcal D=D(A)\times H_N^3,\quad
\mathcal Y=\mathbb H\times H^1(U;\mathbb R^3).
\]
We use the equivalent spectral norms
\[
\|X\|_{\mathcal X}^2=\|A^{1/2}v\|_2^2+\|Bu\|_2^2,\qquad
\|X\|_{\mathcal D}^2=\|Av\|_2^2+\|B^{3/2}u\|_2^2,
\quad X=(v,u),
\]
and $\|X\|_{\mathcal Y}^2=\|v\|_2^2+\|B^{1/2}u\|_2^2$.
The Dirichlet Stokes form is $(\nabla v,\nabla w)_2$ on $\mathbb V$.
Poincar\'e's inequality gives a strictly positive lower bound for $A$,
and the Dirichlet Stokes regularity estimate gives
$\|v\|_{H^2}\le C\|Av\|_2$ on $D(A)$
(see \cite{GaldiStokes}, Theorem IV.6.1).
The compact form embedding gives a Stokes eigenbasis.
For $B$, the form identity is $\|B^{1/2}u\|_2^2=\|u\|_{H^1}^2$ and
$D(B)=H_N^2$ by Neumann regularity. The spectral definition gives
$D(B^{3/2})=\{u\in D(B):Bu\in H^1\}$. Applying the order-three
Neumann estimate to $(I-\Delta)u=Bu$ with homogeneous Neumann data
identifies this space with $H_N^3$ and gives the equivalence of norms
\cite{TaylorNeumann}. The converse follows directly by applying
$I-\Delta$ to an $H_N^3$ field.

Let $\mathcal J_2(K,E)$ denote the
Hilbert--Schmidt operators from $K$ to a Hilbert space $E$.
The same coefficient $S$ maps $\mathbb H$ to
$\mathcal J_2(K,\mathbb H)$ and $\mathbb V$ to
$\mathcal J_2(K,\mathbb V)$, with $S(0)\in\mathcal J_2(K,\mathbb V)$,
and satisfies
\begin{align*}
&\|S(v)-S(w)\|_{\mathcal J_2(K,\mathbb H)}
 \le L_0\|v-w\|_{L^2},\qquad v,w\in\mathbb H,\\
&\|S(v)-S(w)\|_{\mathcal J_2(K,\mathbb V)}
 \le L_1\|v-w\|_{H^1},\qquad v,w\in\mathbb V.
\end{align*}
{\color{black}These assumptions} imply linear growth in the respective spaces. The
$\mathbb V$-valued assumption supplies the gradient-noise estimate and
the higher-order energy estimates for the velocity equation.
We assume $h\in H_N^2$ and use the prescribed independent noises
$\mathcal W_1,\mathcal W_2$ throughout.

A nonnegative random variable $\tau$ is a stopping time if
$\{\tau\le t\}\in\mathcal F_t$ for every $t\ge0$. A positive stopping
time is called predictable if it admits an announcing sequence of
stopping times $\rho_n<\tau$ with $\rho_n\uparrow\tau$ almost surely.
All solutions below are adapted and progressively measurable, with
the specified strong path regularity.

\begin{defn}[Local strong solution]\label{def:local-strong}
Fix $\varepsilon>0$. On a closed stochastic interval $[\theta,\rho]$, a
local pathwise strong solution is an adapted pair $X=(v,u)$ such that
\[
X\in C([\theta,\rho];\mathcal X)\cap L^2(\theta,\rho;\mathcal D)
\quad\hbox{almost surely},
\]
and, with the given initial value and noises, the projected It\^o
identities hold in $\mathcal Y$ for every $t\in[\theta,\rho]$,
including the endpoint. Their drift and noise are
\begin{align*}
&f_\varepsilon^v(X)=-Av-\Pi\big[(v\cdot\nabla)v+
 \nabla_j(\nabla u^k W_{p_j^k}(u,\nabla u))\big],\\
&f_\varepsilon^u(X)=-(v\cdot\nabla)u+H(u,\nabla u)
                  +\tfrac12(u\times h)\times h,\\
&G(X)(k,r)=(S(v)k,\,r(u\times h)),\qquad (k,r)\in K\oplus\mathbb R.
\end{align*}
{\color{black}On $[0,\tau)$, a local strong solution is a process whose restriction
to each $[0,\rho_k]$ is a local strong solution in the sense above,
where the stopping times $\rho_k$ increase to $\tau$ and satisfy
$\rho_k<\tau$ on $\{\tau>0\}$. On $\{\tau=0\}\in\mathcal F_0$, set
$\rho_k=0$ and take the stopped paths to be constant at the given
initial value. Pathwise uniqueness means that
solutions with the same data and noises agree almost surely on their
common interval.}
\end{defn}

{\color{black}The Ericksen--Leslie system is a widely studied model of nematic
liquid-crystal flow \cites{Os,Fr,Ste}.}
{\color{black}Feng, Hong and Mei~\cite{FHM} studied anisotropic elasticity in a
deterministic approximation.} The Ginzburg--Landau approximation introduced
above allows one to use energy estimates and compactness methods for
unconstrained director fields. Passing
to the limit as $\varepsilon\to0$ requires separate estimates that are
uniform in $\varepsilon$. Here we study the system for fixed
$\varepsilon>0$.

For comparison, the free-boundary first variation of the unconstrained
elastic energy produces the surface pairing with $W_p(u,\nabla u)\nu$.
These two wall operators can differ within
\eqref{eq:density-class}--\eqref{eq:density-ellipticity}.
For example, let $W=\frac a2|p|^2+\frac b2(\tr p)^2$ with $a,b>0$.
At a boundary point with $\nu=e_3$, a local field constant in the
normal coordinate can have $p=e_1\otimes e_1$ as its first derivative.
Then $p\nu=0$ and $W_p\nu=b\nu$. The boundary estimates below use
the prescribed trace in \eqref{1.7}.

{\color{black}Lin and Liu developed the deterministic simplified theory
{\color{black}($k_1=k_2=k_3=1$)}, including global weak solutions of
the penalized model and results on weak and strong solvability of the
Ericksen--Leslie equations \cites{LL95,LL00}.}
{\color{black}For the stochastic counterpart of the penalized
Lin--Liu model, Brze\'zniak, Hausenblas, and Razafimandimby \cite{BHR21}
proved maximal strong solvability with a Laplacian as the principal
part of the director equation.}
{\color{black}Du and Wang established global weak martingale solutions for the
simplified stochastic Ericksen--Leslie system in two dimensions
\cite{DW}.}

{\color{black}The open problem is whether \eqref{1.1}--\eqref{1.3} admits
a unique maximal pathwise strong solution for anisotropic elasticity
under \eqref{1.7}.}

{\color{black}We prove maximal pathwise strong solvability for
\eqref{1.1}--\eqref{1.3} with boundary conditions \eqref{1.7}
on the prescribed stochastic basis.}

\begin{theorem}[Maximal pathwise strong solutions]\label{thm:existence}\label{prop:conditional-maximal}
Let $U\subset\mathbb R^3$ be bounded, connected and smooth, fix
$\varepsilon>0$, and let $W$ satisfy
\eqref{eq:density-class}--\eqref{eq:density-ellipticity}. On every
prescribed stochastic basis with the filtration, noises $\mathcal W_1$,
$\mathcal W_2$ and coefficients $S,h$ specified above, the following
hold for \eqref{1.1}--\eqref{1.3} with boundary conditions \eqref{1.7}.

\textup{(i)} For every $\mathcal F_0$-measurable
$\mathcal X=\mathbb V\times H_N^2$-valued datum in \eqref{1.6}, there
is a unique maximal pathwise strong solution $X=(v,u)$ with lifetime
$\tau^*>0$ almost surely. There are bounded stopping times
$\rho_k<\tau^*$ increasing to $\tau^*$ almost surely. In particular
$\tau^*$ is predictable. On each $[0,\rho_k]$, $X$ is progressively
measurable and almost surely belongs to
\[
 C([0,\rho_k];\mathbb V\times H_N^2)
       \cap L^2(0,\rho_k;D(A)\times H_N^3).
\]
The integral identities hold in $\mathcal Y$ through each endpoint as
in Definition~\ref{def:local-strong}. The maximal solution extends
every local solution with the same datum and noises.

\textup{(ii)} At every almost surely finite stopping time $\theta$, any
$\mathcal F_\theta$-measurable $\mathcal X$-valued datum admits a local
strong solution on a closed interval $[\theta,\widehat\theta]$, with
$\theta<\widehat\theta\le\theta+1$ almost surely. It has the regularity
and endpoint identities in \textup{(i)} on this interval. Solutions with
the same datum and noises are indistinguishable on their common interval.
The initial director may take values throughout $\mathbb R^3$.

\textup{(iii)} Let $\sigma$ be a finite stopping time. A solution on
$[0,\sigma)$ extends strictly beyond $\sigma$ if
$\sup_{0\le t<\sigma}\|X(t)\|_{\mathcal X}<\infty$ almost surely
on $\{\sigma>0\}$. Under this condition,
$\int_0^\sigma\|X(t)\|_{\mathcal D}^2\,dt<\infty$ almost surely.
The solution has a strong $\mathcal F_\sigma$-measurable terminal value
in $\mathcal X$, with the given initial datum used on $\{\sigma=0\}$.
For the maximal solution, almost surely on $\{\tau^*<\infty\}$,
\begin{equation}\label{eq:pivot-blowup}
 \sup_{0\le t<\tau^*}
 \left(\|v(t)\|_{H^1}^2+\|u(t)\|_{H^2}^2\right)=\infty .
\end{equation}
\end{theorem}

{\color{black}The main difficulty is the third-order boundary
estimate. The conormal flux need not vanish under \eqref{1.7}, so the
classical zero-trace G{\SGLring{a}}rding inequality
\cite{GM12}*{Theorem~3.42} does not apply directly.
To solve this problem, we develop a weighted G{\SGLring{a}}rding scheme
that preserves coercivity in boundary coordinates. The assumptions
on $W$ give a symmetric, coercive quadratic form. We split the
principal $W_{pp}$ pairing into coercive terms and cross terms.
Giving the mixed derivatives a larger weight lets the coercive
terms absorb the cross terms and yields the third-order estimate
in Section~2.}
{\color{black}This estimate covers state-dependent anisotropic tensors, including
the case in which the Frank constants $k_1,k_2,k_3$ are not all equal.
{\color{black}This method provides a new way to obtain higher-order
boundary estimates for quasilinear SPDEs with anisotropic Neumann
operators and a comparable boundary structure.}}

{\color{black}The remainder of the paper is organized as follows.
In Section~2 we construct the weighted form and prove the
third-order boundary estimate. In Section~3 we introduce the truncated
Galerkin equations and prove uniform bounds. In Section~4 we
construct local strong solutions, prove pathwise uniqueness and
Galerkin convergence, and establish continuation and the blow-up
alternative.}

\medskip
\noindent\textbf{Disclosure of AI assistance.}\enspace
AI-assisted tools were used during manuscript preparation to help
check mathematical arguments and revise the exposition.
{\color{black}The authors formulated the problem and developed the
weighted G{\SGLring{a}}rding scheme without AI assistance.} {\color{black}The authors
verified the mathematical arguments and made the final decisions on
the manuscript.}

\section{Boundary energy and Galerkin spaces}

{\color{black}Since $W(q,p)$ is quadratic in $p$, its Hessian $W_{pp}(q)$ is independent
of $p$. In Cartesian coordinates write
\[
 L_qz=(W_{pp})^{\alpha\beta}(q)\partial_{\alpha\beta}z,
 \qquad (W_{pp})_{ij}^{\alpha\beta}=W_{p_\alpha^i p_\beta^j}.
\]
The blocks satisfy
\[
 (W_{pp})^{\alpha\beta}=\big((W_{pp})^{\beta\alpha}\big)^{\mathsf t},
 \qquad
 \sum_{\alpha,\beta}\xi_\alpha\cdot(W_{pp})^{\alpha\beta}(q)\xi_\beta
 \ge \lambda\sum_\alpha|\xi_\alpha|^2 .
\]}
All director components below refer to the fixed Cartesian frame in
$\mathbb R^3$. Fix an $H^2$-bound $R_0$ for $q$. In the coefficient bounds
used to choose the form we allow the radius $R_0+1$, which also
covers smooth approximations of $q$.

\subsection{\textcolor{black}{The weighted Galerkin operator and its domains}}

Use boundary coordinates $y=(s_1,s_2,r)$, where $r$ is inward distance
and the tangential coordinates are pulled back by the nearest-point
projection. The map
{\color{black}
\[
 (s,r)\mapsto s-r\nu(s)
\]}
gives a collar for small $r\ge0$. {\color{black}Take the smooth
double $M$ of $\overline U$ with reflection $\varsigma(s,r)=(s,-r)$.
Fix a smooth positive density $\mu$ and a metric $g$, both invariant
under $\varsigma$, with $g$ product near the seam. Write $\nabla_g$ for
the metric gradient. Take smooth cutoffs $\chi_j$ in a finite atlas,
even in collar charts and paired by reflection in interior charts,
with compact supports and $\sum_j\chi_j^2>0$.}
In interior charts $r$ is the third coordinate. Put
$w_j=\chi_j^2\,\SGLdiff\mu/\SGLdiff y$ and let $a,b\in\{1,2\}$. For $J\ge1$
the scalar form on $M$, with domain $H^2(M)$, is
\begin{equation}\label{sgl:eq:form}
 \begin{aligned}
 &e_M(z,f)=\int_M(zf+\nabla_gz\cdot\nabla_gf)\SGLdiff\mu\\
 &\quad+\sum_j\int w_j
 \bigg(\sum_{a,b}z_{ab}f_{ab}+J\sum_a z_{ar}f_{ar}+z_{rr}f_{rr}\bigg)\SGLdiff y .
 \end{aligned}
\end{equation}
For vector fields, sum the scalar forms over the components. Each
coordinate Hessian is controlled by the second derivative terms of
\eqref{sgl:eq:form}, since the symmetric mixed entries occur at most twice
in its squared norm.

{\color{black}In a change of coordinates} the Hessian transforms
by the invertible tensor square of the Jacobian plus terms bounded by
the first derivatives. Taking the finite sum with weights $\chi_j^2$
and using the order-zero and order-one part yields
\begin{equation}\label{sgl:eq:formequiv}
 c_J\SGLnorm{z}{H^2(M)}^2\le e_M(z,z)\le C_J\SGLnorm{z}{H^2(M)}^2 .
\end{equation}
The principal symbol of the differential expression $P$ for this
form is a sum of the chart symbols
{\color{black}
\[
 \chi_j^2(\sum_{a,b}\xi_a^2\xi_b^2+J\sum_a\xi_a^2\xi_r^2+\xi_r^4)
\]}
in the chart covector coordinates. Each polynomial in parentheses
dominates $\tfrac12|\xi|^4$. Uniform equivalence of the coordinate
norms on the supports and the covering property give
$p_4(x,\xi)\ge c|\xi|^4$ in any smooth choice of cotangent norm.
In the $j$-th chart, with $m_j=\SGLdiff\mu/\SGLdiff y$, the
contribution from that chart's Hessian term is
\[
 m_j^{-1}\left(\sum_{a,b}\partial_{ab}(w_j z_{ab})
       +J\sum_a\partial_{ar}(w_j z_{ar})+\partial_{rr}(w_j z_{rr})\right).
\]
The order-zero and order-one form terms give
$z-\operatorname{div}_\mu(\nabla_gz)$, where
$\operatorname{div}_\mu$ is divergence with respect to $\mu$.
The chart expressions are extended by zero outside their supports.

For $f\in L^2(\mu)$, Riesz representation in the form norm gives a
unique $\mathcal Rf\in H^2(M)$ with
{\color{black}
\[
 e_M(\mathcal Rf,z)=(f,z)_\mu
\]}
for all $z\in H^2(M)$.
This form resolvent is compact on
$L^2(\mu)$ by \eqref{sgl:eq:formequiv} and the compact embedding
$H^2\hookrightarrow L^2$. It is symmetric, since
$(\mathcal Rf,g)_\mu=e_M(\mathcal Rf,\mathcal Rg)$, and injective, since $H^2$ is dense in
$L^2(\mu)$. Its range is dense by symmetry and injectivity. Its
inverse $T$ on $\operatorname{Ran}\mathcal R$ is positive self-adjoint.
Indeed, if $h\in D(T^*)$ and $T^*h=k$, testing against $\mathcal Rf$
gives $(f,h)_\mu=(\mathcal Rf,k)_\mu=(f,\mathcal Rk)_\mu$ for every $f$. Thus
$h=\mathcal Rk$ and $T h=k$. The term $\int z^2\SGLdiff\mu$ gives $T\ge I$.
Integration by parts on the double and density in $H^2(M)$ give
\[
 D(T)=\{z\in H^2(M):Pz\in L^2(\mu)\},\qquad T z=Pz .
\]

{\color{black}The principal-symbol bound makes $P$ elliptic
of order four on the closed double $M$. The elliptic parametrix
\cite{TaylorElliptic}*{Chapter~7, Section~10} gives
\begin{equation}\label{sgl:eq:param}
 QP=I-S_0,\qquad Q:L^2(M)\to H^4(M),\qquad
 S_0:\mathcal D'(M)\to C^\infty(M),
\end{equation}
where $Q$ has order $-4$ and $S_0$ is smoothing. Thus
$z=Q(Pz)+S_0z$ in distributions. For $z\in H^2(M)$ with
$Pz\in L^2(\mu)$, the identity gives $z\in H^4(M)$ and
\[
 \|z\|_{H^4(M)}\le C(\|Pz\|_{L^2(\mu)}+\|z\|_{L^2(\mu)}).
\]
Conversely $P:H^4(M)\to L^2(\mu)$ is bounded. Hence
$D(T)=H^4(M)$ with equivalent norm $\|Tz\|_{L^2(\mu)}$, since
$T\ge I$. The compact self-adjoint inverse gives an orthonormal
eigenbasis with eigenvalues $\gamma_k\ge1$ for $T$.
Iterating the parametrix identity for $Pz=\gamma_k z$
gives smooth eigenfunctions.}

{\color{black}Spectral interpolation gives
$D(T^\theta)=(L^2(\mu),D(T))_{\theta,2}$ for $0<\theta<1$.
Since $D(T)=H^4(M)$ with equivalent norms, Sobolev interpolation
on $M$ identifies this space with $H^{4\theta}(M)$.
Including the endpoints gives}

\begin{equation}\label{sgl:eq:frac}
 D(T^{s/4})=H^s(M), \qquad 0\le s\le4 .
\end{equation}

The reflection preserves \eqref{sgl:eq:form}, so it commutes with the form
resolvent, the operator and its spectral powers. Restrict to the even
subspace, identified with $L^2(U,\mu)$ by the even extension divided
by $\sqrt 2$. Its inverse is restriction multiplied by $\sqrt 2$.
The density and the integrands are reflection invariant after pairing
even arguments, so the normalization cancels the factor two from
the two copies. The corresponding form $e$ on $U$ is the integral
in \eqref{sgl:eq:form} over one half. The even subspace of $H^1(M)$
restricts to $H^1(U)$. For $m=2,3$ it restricts to $H^m_N(U)$.

{\color{black}Across the seam, a piecewise $H^m$ field
belongs to $H^m(M)$ exactly when its derivative traces through
order $m-1$ agree \cite{BrewsterTraces}*{Theorem~5.12}.
Indeed, taking a normal derivative across the seam adds the
surface distribution given by the jump; iteration gives the
higher-order criterion.}

Traces with an even number of normal derivatives agree automatically
for even extension. The remaining trace conditions are
{\color{black}
\[
\begin{aligned}
m=2:\quad &z_r|_{r=0}=0,\\
m=3:\quad &z_r|_{r=0}=0,\qquad
 z_{ar}|_{r=0}=\partial_a(z_r|_{r=0})=0\quad(a=1,2).
\end{aligned}
\]}
Tangential differentiation commutes with the trace by smooth approximation. Thus the same Neumann condition suffices at both
orders. A smooth even mode also has $z_{rrr}=0$ at $r=0$.

{\color{black}We still write $T$ for the even realization, which provides the
director Galerkin modes.} Let $Q_m$ be its
first-$m$ spectral projector, applied to each component.
It is orthogonal and strongly convergent to the identity in each
spectral norm in \eqref{sgl:eq:frac}. In particular the director energy
is
{\color{black}
\[
 e(z,f)=(T^{1/2}z,T^{1/2}f)_\mu
\]}
on $H^2_N$.
For $z\in H^3_N$, $f\in H^1(U)$, define
\begin{equation}\label{sgl:eq:b}
 b(z,f)=(T^{3/4}z,T^{1/4}f)_\mu,\qquad
 |b(z,f)|\le C_J\SGLnorm{z}{H^3}\SGLnorm{f}{H^1}.
\end{equation}
For $f\in H_N^2$ this equals $e(z,f)$ by the eigenfunction
expansion.

{\color{black}For smooth even spectral sums, transfer} one derivative
from $f$ to $w_jz_{\alpha\beta}$ in each second-order term of
\eqref{sgl:eq:form}. In the $ab$ and $ar$ terms the transfer
uses $\partial_a$ and thus has no physical boundary contribution.
In the $rr$ term the boundary contribution contains $f_r=0$.
The resulting identity is
\begin{equation}\label{sgl:eq:bweak}
\begin{aligned}
 &b(z,f)=\int_U(z\cdot f+\nabla_gz:\nabla_gf)\SGLdiff\mu\\
 &\quad-\sum_j\int
    \sum_{a,b}\partial_a(w_jz_{ab})\cdot\partial_b f\,\SGLdiff y\\
 &\quad-\sum_j\int\left(
 J\sum_a\partial_a(w_jz_{ar})\cdot\partial_r f
 +\partial_r(w_jz_{rr})\cdot\partial_r f\right)\SGLdiff y .
\end{aligned}
\end{equation}
Both sides are continuous on $H_N^3\times H^1$, and the even
spectral sums are dense there in each argument. Thus
\eqref{sgl:eq:bweak} holds for every $f\in H^1$ without any boundary
condition on $f$. If $z=Q_mz$, then
{\color{black}
\[
 (Tz,f)_\mu=e(z,Q_m f)
\]}
for every $f\in L^2(\mu)$ by spectral orthogonality. For $f\in H^1$
this value also equals $b(z,f)$. {\color{black}Even extension is used to
construct the weighted form and its modes. The estimates for $W_{pp}(q)$
are taken on $U$.}

\begin{lemma}\label{lem:adapted-principal}
For the $H^2$-radius $R_0>0$ fixed above, one can choose $J=J_{R_0}$
so that, for every $\|q\|_{H^2}\le R_0$ and $z\in H_N^3$,
\[
 b(z,L_q z)\le -c_{R_0}\|z\|_{H^3}^2+C_{R_0}\|z\|_{H^2}^2,
 \qquad c_{R_0}>0 .
\]
\end{lemma}

\begin{proof}

In a chart the chain rule gives
\begin{equation}\label{sgl:eq:coeff}
 \begin{aligned}
 L_qz&=B^{ij}z_{ij}+d^iz_i,\\
 B^{ij}&=(\partial_\alpha y^i)\SGLWblock{\alpha}{\beta}(q)(\partial_\beta y^j),
 \qquad d^i=\SGLWblock{\alpha}{\beta}(q)\partial_{\alpha\beta}y^i .
 \end{aligned}
\end{equation}
All coordinate coefficients and their needed derivatives are bounded
on slightly enlarged cutoff supports. Since $q\in H^2$,
Sobolev embedding gives $q\in L^\infty$ and $\nabla q\in L^6$.
The chain rule, major symmetry and the uniformly invertible chart
Jacobians give, uniformly over the finite atlas,
\begin{equation}\label{sgl:eq:Bpositive}
B^{ij}=(B^{ji})^{\mathsf t},\qquad
 \ell|\Xi|^2\le \sum_{ij}\Xi_i\cdot B^{ij}\Xi_j\le M_0|\Xi|^2,
\end{equation}
\begin{equation}\label{sgl:eq:Bregular}
\SGLnorm{B}{\infty}+\SGLnorm{d}{\infty}
       +\SGLnorm{\nabla B}{6}+\SGLnorm{\nabla d}{6}\le C_{R_0}.
\end{equation}
Here $\ell>0$ and $M_0$ can be chosen before $J$. Differentiating
$d^iz_i$ gives products $(\partial_j d^i)z_i$ and $d^iz_{ij}$.
The former is bounded in $L^2$ by $L^6\cdot L^3$, and
$\SGLnorm{Dz}{3}\le C\SGLnorm{z}{H^2}$. Hence
{\color{black}
\[
 \SGLnorm{d^iz_i}{H^1}\le C_{R_0}\SGLnorm{z}{H^2}.
\]}
Similarly, differentiating $B^{ij}z_{ij}$ and using
$\SGLnorm{D^2z}{3}\le C\SGLnorm{z}{H^3}$ gives
$\SGLnorm{L_qz}{H^1}\le C_{R_0}\SGLnorm{z}{H^3}$.

We split the third derivatives into tangential, mixed and normal
blocks. The two transfers in \eqref{sgl:eq:twoibp} recover the
coercive terms, and the weight $J$ absorbs the mixed terms from
the other two blocks.

Take $z$ a smooth even mode sum and $q$ smooth on $\overline U$.
For one chart write $w=w_j$ and $f=L_qz$, with integrals over the
physical chart. In the equivalent strong calculation of
\eqref{sgl:eq:bweak}, the second derivative terms yield
$\sum_{ab}\partial_{ab}(wz_{ab})$,
$J\sum_a\partial_{ra}(wz_{ar})$ and $\partial_{rr}(wz_{rr})$,
after cancellation of the chart density in the pairing.

{\color{black}Integration by parts in} $b,r,r$, respectively, gives the expressions
\begin{equation}\label{sgl:eq:firstibp}
 -\sum_{ab}\int\partial_a(wz_{ab})\cdot\partial_b f,\qquad
 -J\sum_a\int\partial_a(wz_{ar})\cdot\partial_r f,\qquad
 -\int\partial_r(wz_{rr})\cdot\partial_r f .
\end{equation}
There are no chart-edge terms by compact support. At the physical
boundary $r=0$, the first transfer is tangential. In the second,
$z_{ar}=\partial_a z_r=0$ on the boundary, so
$\partial_a(wz_{ar})=0$ there. In the third,
$\partial_r(wz_{rr})=w_rz_{rr}+wz_{rrr}=0$, since $w$ and $z$
are smooth and even.

The terms in \eqref{sgl:eq:firstibp} in which all three derivatives on
each side hit $z$ are $I_t+JI_m+I_n$, where
\[
\begin{aligned}
&I_t=-\sum_{abij}\int w z_{aab}\cdot B^{ij}z_{ijb},
 \qquad I_m=-\sum_{aij}\int w z_{aar}\cdot B^{ij}z_{ijr},\\
 & I_n=-\sum_{ij}\int w z_{rrr}\cdot B^{ij}z_{ijr}.
\end{aligned}
\]
For each term needed in the two transfers below the exact identity is
\begin{equation}\label{sgl:eq:twoibp}
\begin{aligned}
&-\int w g_{aa}\cdot B^{ij}g_{ij}
 = -\int w g_{ai}\cdot B^{ij}g_{aj}
     +\int g_a\cdot\partial_a(w B^{ij})g_{ij}\\
&\qquad -\int g_a\cdot\partial_i(w B^{ij})g_{aj}
     +\int_{\partial} n_i w g_a\cdot B^{ij}g_{aj}.
\end{aligned}
\end{equation}
Here $n_i$ is the outward normal in the coordinate integration.
The first transfer is in $a$, which is tangential. It leaves
$\int g_a\cdot wB^{ij}\partial_i g_{aj}$ and the first differentiated
coefficient in \eqref{sgl:eq:twoibp}. Transferring $\partial_i$ gives
the first term, the second differentiated coefficient and the stated
boundary term.

{\color{black}Denote the squared third-derivative blocks by
\[
 Z_t^2=\sum_{a,b,c=1}^2|z_{abc}|^2,\qquad
 Z_m^2=\sum_{a=1}^2\sum_{i=1}^3|z_{ari}|^2,\qquad
 Z_n^2=|z_{rrr}|^2 .
\]
Apply \eqref{sgl:eq:twoibp} with $g=z_b$ to the purely tangential
terms of $I_t$ and with $g=z_r$ to all of $I_m$. There is no boundary
contribution in the first case; in the second the boundary factor
contains $g_a=z_{ar}=0$. The $rr$ term in $I_n$ is coercive directly.
Using \eqref{sgl:eq:Bpositive} and Young's inequality, the leading
terms in these blocks are bounded above, with $A_b=\int wZ_b^2$
for $b=t,m,n$, respectively by
\[
 -\tfrac{\ell}{2}A_t+C_tA_m,\qquad
 -\ell A_m,\qquad
 -\tfrac{\ell}{2}A_n+C_nA_m.
\]
Terms with a differentiated coefficient or cutoff are estimated below.
The constants $C_t,C_n$ depend only on $\ell,M_0$ and the dimension.}
Choose $J\ge1$ so that
{\color{black}
\[
 J\ell>C_t+C_n+1,
\]}
uniformly
over all chart supports. {\color{black}The combined leading terms are then bounded above by} $-c_0\sum_j\int w_j(Z_t^2+Z_m^2+Z_n^2)$ for a fixed $c_0>0$.

We give the error bounds prior to absorption. Put
$L=\SGLnorm{z}{H^2(U)}$, $H_3=\SGLnorm{z}{H^3(U)}$.
The localized $L^3$-norm of $D^2z$ satisfies
\begin{equation}\label{sgl:eq:interpol}
 \SGLnorm{D^2z}{3}\le \SGLnorm{D^2z}{2}^{1/2}\SGLnorm{D^2z}{6}^{1/2}
 \le C L^{1/2}H_3^{1/2}
\end{equation}
on the finite supports, using coordinate changes and $H^1\hookrightarrow L^6$.
{\color{black}In \eqref{sgl:eq:firstibp} and
\eqref{sgl:eq:twoibp}, terms differentiating $B$ are estimated by
\[
 C_J\SGLnorm{\partial B}{6}\SGLnorm{D^2z}{3}
     \bigl(\SGLnorm{D^3z}{2}+\SGLnorm{D^2z}{2}\bigr).
\]
The last summand covers the terms where the cutoff is also
differentiated. Terms differentiating only the cutoff are bounded
by $C_{R_0,J}LH_3$. The first-order term of \eqref{sgl:eq:coeff}
has the same bound by its $H^1$ estimate, as does the order-two
expression from the lower-order form terms paired in $L^2(\mu)$.}

{\color{black}By \eqref{sgl:eq:interpol}, the errors total at
most $C_{R_0,J}(LH_3+L^{1/2}H_3^{3/2})$. Young's inequality
bounds this by $\delta H_3^2+C_{\delta,R_0,J}L^2$
for any $\delta>0$. The weighted chart squares control $H_3^2$
up to $CL^2$: the third-order chain rule has an invertible
principal part, and the sum of squared cutoffs has a positive
lower bound. Choosing $\delta$ below the resulting coercive
coefficient gives}

\begin{equation}\label{sgl:eq:weighted-principal}
 b(z,L_qz)\le -c_{R_0}\SGLnorm{z}{H^3(U)}^2+C_{R_0}\SGLnorm{z}{H^2(U)}^2 .
\end{equation}
To pass to the claimed class, approximate $q$ in $H^2(U)$ by
smooth functions on the closure. The coefficient bounds may be taken
at radius $R_0+1$ from the outset.

{\color{black}The chain rule gives} convergence
of $\SGLWpp(q)$ in $L^\infty$ and its gradient in $L^6$, and
\eqref{sgl:eq:coeff} gives operator convergence $H^3\to H^1$.

{\color{black}Approximate} $z$ in $H^3_N$ by the even spectral sums.
The continuity in \eqref{sgl:eq:b} and the mapping bound for $L_q$
then pass \eqref{sgl:eq:weighted-principal} to $z\in H^3_N$. In particular this
last passage uses only the first normal trace of $z$.

\end{proof}

\section{A truncated equation on the prescribed basis}

Use the spaces from Section~1:
{\color{black}
\[
 \mathcal X=\mathbb V\times H_N^2,\qquad
 \mathcal D=D(A)\times H_N^3,\qquad
 \mathcal Y=\mathbb H\times H^1(U;\mathbb R^3),
\]}
where $A$ is the Dirichlet Stokes operator. Retain the original $\mathcal{X}$-norm in the cutoff.
Fix $R>0$, and choose $R_0>C_U R$ in Lemma~\ref{lem:adapted-principal} so that it
covers the director of every state in the physical $\mathcal{X}$-ball.
Equip the pivot $\mathcal{H}_R$, which has underlying space $\mathcal{X}$, with
\[
 (x,z)_R=(A^{1/2}x_v,A^{1/2}z_v)_{L^2}+e(x_u,z_u).
\]
Write $\SGLnorm{x}{R}$ for its norm and $\SGLnorm{\cdot}{\mathrm{HS},R}$ for
the Hilbert--Schmidt norm with this target. {\color{black}By
\eqref{sgl:eq:formequiv}, the pivot norm is equivalent to the original
$\mathcal X$-norm.}

{\color{black}A drift $f\in\mathcal Y$ acts on test fields $z\in\mathcal D$ through
the duality induced by the weighted pivot. We denote this map by}
{\color{black}$\mathcal E_R:\mathcal Y\to\mathcal D^*$}{\color{black}.
The subscript $R$ records the dependence of the director weight
$J$ on the cutoff radius through $R_0$.}
Explicitly,
\begin{equation}\label{sgl:eq:duality}
 \SGLpair{\SGLdualembed  f}{z}=(f_v,A z_v)_{L^2}+b(z_u,f_u),
 \qquad f\in\mathcal{Y},\quad z\in\mathcal{D} .
\end{equation}
Indeed, if $\lambda_k$ and $\gamma_k$ denote the Stokes and
director eigenvalues, the diagonal pairing weights are $\lambda_k$
and $\gamma_k$. The corresponding squared norm weights in
$\mathcal{D}$ are $\lambda_k^2,\gamma_k^{3/2}$, and in $\mathcal{Y}$ they
are $1,\gamma_k^{1/2}$. Thus Cauchy--Schwarz gives a bounded
pairing and every continuous functional on $\mathcal{D}$ is represented
by exactly one $f\in\mathcal{Y}$, by the weighted $\ell^2$
representation. Also $\SGLdualembed f$ is the pivot embedding for
$f\in\mathcal{X}$. Let
{\color{black}
\[
 J_m=\operatorname{diag}(P_m,Q_m),
\]}
with
$P_m$ the Stokes spectral projection. It is orthogonal
in the pivot, as well as in the indicated equivalent spectral
norms on $\mathcal{Y},\mathcal{D}$, and converges strongly in all three spaces.
Termwise pairing gives
\begin{equation}\label{sgl:eq:proj}
 \SGLpair{\SGLdualembed  J_m f}{z}=\SGLpair{\SGLdualembed  f}{J_m z},
 \qquad \SGLpair{\SGLdualembed  f}{z_m}=(J_m f,z_m)_R
 \quad (z_m=J_m z_m).
\end{equation}

With $F$ the remainder after subtracting the two principal
terms, the physical coefficients in Section~1 are
\[
 f_\varepsilon(x)=(-A x_v,L_{x_u}x_u)+F(x),\qquad
 G(x)(k,r)=(S(x_v)k,r(x_u\times h)).
\]
In particular, $F$ contains the whole divergence of the elastic
stress, the two transports, {\color{black}the terms quadratic in $\nabla u$ from the molecular field}, the penalty $\varepsilon^{-2}u(1-|u|^2)$, and
the correction $\frac12(u\times h)\times h$.
In the following identities use $u^i_\alpha=\partial_\alpha u^i$,
$u^i_{\alpha\beta}=\partial_{\alpha\beta}u^i$, and write
$\partial_{u^k}$ for differentiation of a coefficient in its
director argument. Quadraticity gives
$W=\frac12 \SGLWcomp{\alpha}{\beta}{i}{j}(u)u^i_\alpha u^j_\beta$
at $p=\nabla u$. Its major symmetry gives
$W_{p_\alpha^i}=\SGLWcomp{\alpha}{\beta}{i}{j}u^j_\beta$.
The elastic molecular field and the stress divergence are
\begin{equation}\label{sgl:eq:physical-tensors}
\begin{aligned}
&(\partial_\alpha W_{p_\alpha}-W_u)^i
   = \SGLWcomp{\alpha}{\beta}{i}{j}u^j_{\alpha\beta}
     +(\partial_{u^k}\SGLWcomp{\alpha}{\beta}{i}{j})u^k_\alpha u^j_\beta
     -\tfrac12(\partial_{u^i}\SGLWcomp{\alpha}{\beta}{j}{k})u^j_\alpha u^k_\beta,\\
 &\partial_\alpha(u^k_i W_{p_\alpha^k})
   =u^k_{i\alpha} \SGLWcomp{\alpha}{\beta}{k}{\ell} u^\ell_\beta
     +u^k_i \SGLWcomp{\alpha}{\beta}{k}{\ell} u^\ell_{\alpha\beta}
     +u^k_i(\partial_{u^m} \SGLWcomp{\alpha}{\beta}{k}{\ell})u^m_\alpha u^\ell_\beta .
\end{aligned}
\end{equation}
Here all coefficients are evaluated at $u$ and repeated indices
are summed. {\color{black}Differentiating the principal term in the first
line with respect to $x_\ell$ gives}
$\SGLWcomp{\alpha}{\beta}{i}{j}u^j_{\alpha\beta\ell}
+(\partial_{u^k}\SGLWcomp{\alpha}{\beta}{i}{j})u_\ell^k u_{\alpha\beta}^j$.
For each of the two lower-order terms, use the identity
\begin{equation}\label{sgl:eq:quadratic-derivative}
 \partial_\ell\big(a(u)u_\alpha^j u_\beta^k\big)
 =a(u)\big(u_{\alpha\ell}^j u_\beta^k+u_\alpha^j u_{\beta\ell}^k\big)
 +(\partial_{u^b}a)(u)u_\ell^b u_\alpha^j u_\beta^k ,
\end{equation}
{\color{black}with $a$ the corresponding signed coefficient built from a derivative
of $W_{pp}$.}
These equalities hold weakly for $u\in H_N^3$ by smooth approximation,
the uniform bound on $u$ and the $L^6 L^3$ and $L^6 L^6 L^6$
product estimates below.
Put $q_x=s_x x$, $s_x=\min(1,R/\SGLnorm{x}{\mathcal{X}})$ for $x\ne0$,
and $s_0=1$. Use
\begin{equation}\label{sgl:eq:coefftr}
 f_R(x)=(-A x_v,L_{(q_x)_u}x_u)+F(q_x), \qquad G_R(x)=G(x).
\end{equation}
These agree with the physical coefficients on the closed ball.
The second derivatives in $L_{(q_x)_u}x_u$ act on $x_u$.

\begin{lemma}\label{lem:radial-LM}
The drift $\SGLdualembed f_R:\mathcal D\to\mathcal D^*$ is continuous. There are
$c,C>0$ such that, writing $w=x-y$, one has
\begin{equation}\label{sgl:eq:coerc}
2\SGLpair{\SGLdualembed  f_R(x)}{x}+\SGLnorm{G(x)}{\mathrm{HS},R}^2
 \le -c\SGLnorm{x}{\mathcal{D}}^2+C(1+\SGLnorm{x}{R}^2),
\end{equation}
\begin{equation}\label{sgl:eq:growth}
\SGLnorm{f_R(x)}{\mathcal{Y}}\le C(1+\SGLnorm{x}{\mathcal{D}}),
\end{equation}
\begin{equation}\label{sgl:eq:localmon}
\begin{aligned}
&2\SGLpair{\SGLdualembed (f_R(x)-f_R(y))}{w}+\SGLnorm{G(x)-G(y)}{\mathrm{HS},R}^2\\
&\qquad\le -c\SGLnorm{w}{\mathcal{D}}^2+C(1+\SGLnorm{y}{\mathcal{D}}^2)\SGLnorm{w}{R}^2 .
\end{aligned}
\end{equation}
Here the Hilbert--Schmidt norm takes values in the chosen pivot.
\end{lemma}

\begin{proof}

Let $Z_{\mathrm{sp}}=H^{3/2}(U;\mathbb R^3)
\times H^{5/2}(U;\mathbb R^3)$. Sobolev embedding and
interpolation give
\begin{equation}\label{sgl:eq:mid}
 \SGLnorm{p}{Z_{\mathrm{sp}}}
 \le C\SGLnorm{p}{\mathcal{X}}^{1/2}\SGLnorm{p}{\mathcal{D}}^{1/2},\qquad
 \SGLnorm{\nabla p_v}{3}+\SGLnorm{D^2p_u}{3}
 \le C\SGLnorm{p}{Z_{\mathrm{sp}}}.
\end{equation}
Here the interpolation is at the midpoint of $H^1,H^2$ and
$H^2,H^3$, respectively, and $H^{1/2}\hookrightarrow L^3$
in dimension three. Let $p=(v,u)$ and $\widetilde p$ be in
the physical $\mathcal{X}$-ball, and $d=p-\widetilde p$. We verify
\begin{equation}\label{sgl:eq:Fgrowth}
\SGLnorm{F(p)}{\mathcal{Y}}\le C(1+\SGLnorm{p}{\mathcal{D}}^{1/2}),
\end{equation}
\begin{equation}\label{sgl:eq:Fdiff}
\SGLnorm{F(p)-F(\widetilde p)}{\mathcal{Y}}
 \le C\bigl(\SGLnorm{d}{Z_{\mathrm{sp}}}+
                 (1+\SGLnorm{\widetilde p}{\mathcal{D}})\SGLnorm{d}{\mathcal{X}}\bigr).
\end{equation}
For the stress,
{\color{black}
\[
 W_p(u,\nabla u)=\SGLWpp(u)\nabla u.
\]}
Applying a
derivative to $\partial_k u\cdot(\SGLWpp(u)\nabla u)_j$ produces
a coefficient times a product of one first and one second
derivative, and a coefficient derivative times three first
derivatives. The same product types occur when differentiating
{\color{black}the terms quadratic in $\nabla u$ in \eqref{sgl:eq:physical-tensors}.}
The $L^2$ bounds on these two product types use
$\SGLnorm{\nabla u}{6}\SGLnorm{D^2u}{3}$ and
$\SGLnorm{\nabla u}{6}^3$. To take differences, a product with
two factors and a coefficient $a(u)$ is expanded as
\[
 a(u) A B-a(\widetilde u)\widetilde A\widetilde B
 =a(u)A(B-\widetilde B)
   +a(u)(A-\widetilde A)\widetilde B
   +(a(u)-a(\widetilde u))\widetilde A\widetilde B .
\]
For $A=\nabla u$ and $B=D^2u$, the first term is controlled
by $C\SGLnorm{d}{Z_{\mathrm{sp}}}$, the second by
$C\SGLnorm{d}{\mathcal{X}}\SGLnorm{D^2\widetilde u}{3}$, and the third by
$C\SGLnorm{d}{\mathcal{X}}\SGLnorm{\nabla\widetilde u}{6}
\SGLnorm{D^2\widetilde u}{3}$. We used
$\SGLnorm{a(u)-a(\widetilde u)}{\infty}\le C\SGLnorm{d}{\mathcal{X}}$,
by the bounded coefficient derivatives on the range of the ball.

{\color{black}For a cubic product}, use the telescoping identity
{\color{black}
\[
\begin{aligned}
 ABC-\widetilde A\widetilde B\widetilde C
  ={}&AB(C-\widetilde C)+A(B-\widetilde B)\widetilde C\\
     &+(A-\widetilde A)\widetilde B\widetilde C .
\end{aligned}
\]} The coefficient
difference multiplies $\widetilde A\widetilde B\widetilde C$.
H\"older's inequality with exponents $6,6,6$ bounds the three
product differences by $C_R\|\nabla d_u\|_6$ in $L^2$.
The coefficient difference is estimated in $L^\infty$.
In undifferentiated quadratic
terms, $L^6\cdot L^3\subset L^2$ gives the same bounds,
with the low $L^3$-norm controlled by the $L^6$-norm on $U$.

For velocity transport use $v$ in $L^6$ and $\nabla v$ in
$L^3$. The director transport and its first derivatives consist
of $v\nabla u$, $vD^2u$ and $\nabla u\,\nabla v$ with the
corresponding contractions. Write $d_v=v-\widetilde v$ and
$d_u=u-\widetilde u$. The velocity transport difference is
{\color{black}
\[
 v\cdot\nabla d_v+d_v\cdot\nabla\widetilde v,
\]}
with bound
$\|v\|_6\|\nabla d_v\|_3+\|d_v\|_6\|\nabla\widetilde v\|_3$.
For the director difference the product rule gives, componentwise,
\[
 \begin{aligned}
 &v\nabla d_u+d_v\nabla\widetilde u,\qquad
 vD^2d_u+d_vD^2\widetilde u,\\
 &\nabla u\,\nabla d_v+\nabla d_u\,\nabla\widetilde v .
 \end{aligned}
\]
H\"older's inequality bounds their $L^2$ norms, respectively, by
\[
 \begin{aligned}
 &\|v\|_6\|\nabla d_u\|_3+\|d_v\|_6\|\nabla\widetilde u\|_3,\qquad
 \|v\|_6\|D^2d_u\|_3+\|d_v\|_6\|D^2\widetilde u\|_3,\\
 &\|\nabla u\|_6\|\nabla d_v\|_3+
 \|\nabla d_u\|_6\|\nabla\widetilde v\|_3.
 \end{aligned}
\]
The Leray projection on the velocity equation is a contraction in $L^2$.

For $P_\varepsilon(u)=\varepsilon^{-2}u(1-|u|^2)$, the identity
\[
 \varepsilon^2(P_\varepsilon(u)-P_\varepsilon(\widetilde u))
 =(1-|u|^2)d_u-\widetilde u\big((u+\widetilde u)\cdot d_u\big)
\]
and the $H^2$ algebra estimate give
$\|P_\varepsilon(u)-P_\varepsilon(\widetilde u)\|_{H^1}
\le C\varepsilon^{-2}(1+R^2)\|d_u\|_{H^2}$ and
$\|P_\varepsilon(u)\|_{H^1}\le C\varepsilon^{-2}(R+R^3)$.
The linear It\^o correction difference has $H^1$ bound
$C\|h\|_{H^2}^2\|d_u\|_{H^2}$.
These estimates prove \eqref{sgl:eq:Fgrowth} by \eqref{sgl:eq:mid}
and prove \eqref{sgl:eq:Fdiff} since
$\SGLnorm{\widetilde p}{Z_{\mathrm{sp}}}\le
 C(1+\SGLnorm{\widetilde p}{\mathcal{D}})$.

The map $q_x$ is the metric projection on the original Hilbert
$\mathcal{X}$-ball. The two projection inequalities with comparison
points $q_y,q_x$, respectively, give
{\color{black}
\[
 \SGLnorm{q_x-q_y}{\mathcal{X}}^2\le(x-y,q_x-q_y)_\mathcal{X},
\]}
hence
nonexpansiveness. The scalar function $r\mapsto\min(1,R/r)$,
with its value at zero, is Lipschitz with constant $1/R$,
by differentiation for $r>R$ and continuity at $R$.
For $w=x-y$, $q_x-q_y=s_x w+(s_x-s_y)y$ therefore gives
\[
 \SGLnorm{q_x-q_y}{Z_{\mathrm{sp}}}
 \le \SGLnorm{w}{Z_{\mathrm{sp}}}
       +R^{-1}\SGLnorm{w}{\mathcal{X}}\SGLnorm{y}{Z_{\mathrm{sp}}}.
\]
For $E=C((q_x)_u)-C((q_y)_u)$, the chain rule gives
\begin{equation}\label{sgl:eq:coefdifference}
 \SGLnorm{E}{\infty}+\SGLnorm{\nabla E}{6}\le C\SGLnorm{w}{\mathcal{X}}.
\end{equation}
In the derivative estimate subtract the derivative factors
$\nabla(q_x)_u-\nabla(q_y)_u$ in $L^6$ and then the
coefficient factors $C'((q_x)_u)-C'((q_y)_u)$ in $L^\infty$.
The remaining $L^6$-norm is bounded on the ball.
Thus
\[
 \SGLnorm{E^{ij}(y_u)_{ij}}{H^1}
 \le C(\SGLnorm{E}{\infty}+\SGLnorm{\nabla E}{6})\SGLnorm{y_u}{H^3}
 \le C\SGLnorm{w}{\mathcal{X}}\SGLnorm{y}{\mathcal{D}},
\]
where a derivative of $E$ is paired with $D^2 y_u$ in $L^3$.
Split the principal director difference into
$L_{(q_x)_u}w_u+E^{ij}(y_u)_{ij}$. The first term satisfies
\eqref{sgl:eq:weighted-principal}, and the Stokes difference gives
$-\SGLnorm{A w_v}{2}^2$ in the pairing. Using \eqref{sgl:eq:duality}
and \eqref{sgl:eq:Fdiff}, the remaining drift terms are bounded by
\[
 C\SGLnorm{w}{\mathcal{D}}\bigl(\SGLnorm{w}{\mathcal{X}}^{1/2}\SGLnorm{w}{\mathcal{D}}^{1/2}
              +(1+\SGLnorm{y}{\mathcal{D}})\SGLnorm{w}{\mathcal{X}}\bigr).
\]
Apply the two Young bounds from Section~2 with
$H_3=\SGLnorm{w}{\mathcal D}$ and $L=\SGLnorm{w}{\mathcal X}$.
For the linear product include $1+\SGLnorm{y}{\mathcal D}$ in its
coefficient. The two remainder constants have orders
$\delta^{-3}$ and $\delta^{-1}(1+\SGLnorm{y}{\mathcal D}^2)$,
respectively. After choosing $\delta$ below the available
principal dissipation and using norm equivalence, this gives
{\color{black}
\[
 C(1+\SGLnorm{y}{\mathcal{D}}^2)\SGLnorm{w}{R}^2.
\]}
The $\mathbb V$-valued condition on $S$ gives a global Hilbert--Schmidt
Lipschitz bound in its velocity pivot. Multiplication by $h$
is bounded on $H^2$, and for $u,h\in H^2_N$ the product rule
gives
{\color{black}
\[
 \partial_\nu(u\times h)=0.
\]}
This trace identity follows
first for smooth Neumann fields and then by spectral approximation
in $H^2_N$ and continuity of the trace and product.
It follows that
\[
 \SGLnorm{G(x)-G(y)}{\mathrm{HS},R}\le C\SGLnorm{x-y}{R},
 \qquad \SGLnorm{G(x)}{\mathrm{HS},R}^2\le C(1+\SGLnorm{x}{R}^2).
\]
Combining the preceding bounds gives \eqref{sgl:eq:localmon}.
For the first one apply \eqref{sgl:eq:weighted-principal} to $x_u$ and
\eqref{sgl:eq:Fgrowth} to $q_x$, with $\SGLnorm{q_x}{\mathcal{D}}\le\SGLnorm{x}{\mathcal{D}}$.
Write $F=F^{(0)}+(0,P_\varepsilon)$, where $F^{(0)}$ omits the
penalty. Its contribution is bounded by
{\color{black}
\[
 C_R(\|x\|_{\mathcal D}+\|x\|_{\mathcal D}^{3/2}).
\]}
The penalty contributes at most $C_R\varepsilon^{-2}\|x\|_{\mathcal D}$,
since $q_x$ lies in the radius-$R$ ball. Use Young's inequalities
with exponents $2,2$ and $4/3,4$ for $F^{(0)}$, and $2,2$ for
the penalty. Choose the sum of the absorption coefficients
below the principal dissipation, then add the diffusion growth bound. The second inequality follows
from $\SGLnorm{L_{(q_x)_u}x_u}{H^1}\le C\SGLnorm{x_u}{H^3}$
and \eqref{sgl:eq:Fgrowth}. This gives the stated coercivity, growth and difference bounds.

The product and coefficient difference estimates also give local
Lipschitz continuity $\mathcal{D}\to\mathcal{Y}$, by bounding $s_x-s_y$
and $\SGLnorm{y}{\mathcal{D}}$ on bounded subsets of $\mathcal{D}$.
More precisely, \eqref{sgl:eq:Fdiff},
\eqref{sgl:eq:coefdifference} and the spectral norm equivalences give
\begin{equation}\label{sgl:eq:drift-strong-diff}
 \|f_R(x)-f_R(y)\|_{\mathcal Y}
 \le C\|x-y\|_{\mathcal D}
      +C(1+\|y\|_{\mathcal D})\|x-y\|_{\mathcal X}.
\end{equation}
Thus the drift map into $\mathcal{D}^*$ is continuous.
The constants are independent of the Galerkin dimension, and
may depend on $U$, the atlas, the ellipticity constant, the
coefficient derivative bounds on the director range, $R$, $h$,
the noise bounds and the chosen {\color{black}weighted energy}. The choice
of $J$ and the principal estimate depend only on spatial data
and the coefficient range.

{\color{black}In the difference estimate} the penalty pairing
is bounded separately by
{\color{black}
\[
 C_R\varepsilon^{-2}\|w\|_\mathcal D\|w\|_\mathcal X.
\]}
Thus the penalty contributes at most $C_R\varepsilon^{-2}$ to
the drift growth constant and at most $C_R\varepsilon^{-4}$
after quadratic Young absorption in the energy and difference bounds.
These bounds are used for each fixed $\varepsilon$.

\end{proof}

\subsection{Galerkin equations on the prescribed basis}

Fix a deterministic horizon $t_*>0$ and bounded
$\mathcal{F}_0$-measurable $x_0\in\mathcal{X}$. The variational Galerkin equation,
by \eqref{sgl:eq:proj}, is the finite-dimensional It\^o equation
\begin{equation}\label{sgl:eq:gal}
 \SGLdiff x_m=J_m f_R(x_m)\SGLdiff t+J_mG(x_m)\SGLdiff\mathcal{W},\qquad x_m(0)=J_mx_0.
\end{equation}
{\color{black}Convert the physical equation to It\^o form
before projecting in \eqref{sgl:eq:gal}; the director correction
is therefore $\tfrac12Q_m((u_m\times h)\times h)$. The projection
preserves the Hilbert--Schmidt bound:
\[
 \|J_mG(x)\|_{\mathrm{HS},R}\le\|G(x)\|_{\mathrm{HS},R}.
\]
The stochastic integral is the localized $L^2$ limit of the
coordinate sums for the prescribed cylindrical noise.

By Lemma~\ref{lem:radial-LM}, the mode coefficients are locally
Lipschitz. Composing them with radial projection onto a ball of
radius $N$ makes them globally Lipschitz. The Picard map $\Phi$
then satisfies
\[
 \|\Phi x-\Phi y\|_{L^2(\Omega;C_t\mathcal H_R)}^2
 \le C_N(t^2+t)\|x-y\|_{L^2(\Omega;C_t\mathcal H_R)}^2 .
\]
Picard iteration gives the adapted solution on the prescribed basis.
Stopping at the first exits and comparing on overlaps, including
the exit by continuity, gives the maximal mode solution.}

\subsection{Moment bounds}

Let $E_m=\SGLnorm{x_m}{R}^2$ and let the energy martingale be
\[
 M_m(t)=2\int_0^t(x_m,J_mG(x_m)\SGLdiff\mathcal W)_R .
\]
Applying It\^o's formula and using \eqref{sgl:eq:coerc} and
\eqref{sgl:eq:proj}, we obtain
\begin{equation}\label{sgl:eq:ItoEnergy}
 \SGLdiff E_m+c\SGLnorm{x_m}{\mathcal{D}}^2\SGLdiff t
 \le C(1+E_m)\SGLdiff t+\SGLdiff M_m .
\end{equation}
The notation $[M_m]$ denotes quadratic variation. Its density is
$4\|G_m(x_m)^*x_m\|_{K_\oplus}^2$.
By the Hilbert--Schmidt bound this gives
{\color{black}
\[
 \SGLdiff[M_m]\le C E_m(1+E_m)\SGLdiff t.
\]}
{\color{black}For $p\ge1$, apply It\^o's formula to $(1+E_m)^p$
up to the first exit $\tau_N$ from the radius-$N$ pivot ball.
The bracket bound makes the It\^o correction at most
$C_p(1+E_m)^p\,\mathrm dt$. For the stopped energy martingale,
BDG and Young's inequality give one half of the expected
supremum plus the time integral on the right below. Thus, with
$U_{m,N}(t)=\mathbb E\sup_{s\le t}(1+E_m(s\wedge\tau_N))^p$,
\[
 U_{m,N}(t)\le C_p\mathbb E(1+E_m(0))^p
              +C_p\int_0^t U_{m,N}(s)\SGLdiff s .
\]
Gronwall's inequality gives a bound uniform in $m,N$.
The exit probabilities then tend to zero as $N\to\infty$,
and Fatou gives the unstopped supremum estimate.
Integrating \eqref{sgl:eq:ItoEnergy}, taking the $p$-th moment,
and applying BDG with
$\int_0^{t_*}E_m(1+E_m)\SGLdiff s
 \le t_*\sup_{s\le t_*}(1+E_m(s))^2$ gives the dissipation term.
Together, these estimates yield}

\begin{equation}\label{sgl:eq:mom}
 \mathbb{E}\sup_{t\le t_*}(1+E_m(t))^p
 +\mathbb{E}\bigg(\int_0^{t_*}\SGLnorm{x_m}{\mathcal{D}}^2\SGLdiff s\bigg)^p
 \le C_{p,R,t_*}\mathbb{E}(1+\SGLnorm{x_0}{R}^2)^p .
\end{equation}

\section{Local solution, pathwise uniqueness and continuation}

\begin{prop}[Local construction on the prescribed basis]\label{prop:local-construction}
Under the domain, density and noise assumptions of Section~1, fix
$\varepsilon>0$. Every bounded $\mathcal F_0$-measurable $\mathcal X$-valued
datum admits a strong solution in the sense of Definition~\ref{def:local-strong}
on a closed interval $[0,\rho]$ with $0<\rho\le1$ almost surely.

{\color{black}Any
two local solutions with the same datum} and noises agree on their common
interval, including common closed endpoints.
\end{prop}

\begin{proof}

Fix a deterministic horizon $t_*>0$ and consider the truncated Galerkin equations from Section~3.

\SGLproofstep{1}{Weak limits on the prescribed basis}

All weak limits below are taken in the closed Hilbert subspaces
of progressively measurable elements of the indicated product
$L^2(\Omega\times(0,t_*))$ spaces. These subspaces are closed:
from a strongly convergent sequence take a subsequence converging
pointwise almost everywhere and use its limit on the progressive
set on which it converges. We use the progressively measurable
representatives for the stochastic integrals, with the usual
identification up to product measure zero.

{\color{black}By \eqref{sgl:eq:mom}},
\eqref{sgl:eq:growth} and the diffusion growth bound, a subsequence has
\[
\begin{aligned}
&x_m \rightharpoonup x &&\text{in }L^2(\Omega\times(0,t_*);\mathcal{D}),\\
 &Y_m:=f_R(x_m) \rightharpoonup Y &&\text{in }L^2(\Omega\times(0,t_*);\mathcal{Y}),\\
 &Z_m:=J_mG(x_m) \rightharpoonup Z
    &&\text{in }L^2(\Omega\times(0,t_*);\mathrm{HS}(K_\oplus,\mathcal{H}_R)).
\end{aligned}
\]
A strong limit for the test process $J_m g\to g$ in the spectral
$\mathcal{Y}$-norm shows that
{\color{black}
\[
 J_mY_m\rightharpoonup Y
\]}
there.
Time integration maps $L^2(\Omega\times(0,t_*);\mathcal{Y})$ boundedly
to itself by Cauchy--Schwarz, and stochastic integration maps
the stated Hilbert--Schmidt space boundedly to
$L^2(\Omega\times(0,t_*);\mathcal{H}_R)$ by the It\^o isometry.
In fact, the integrated squared norms of these two maps are bounded
by $t_*^2\|Y\|_{L^2(\Omega,t;\mathcal Y)}^2$ and
$t_*\|Z\|_{L^2(\Omega,t;\mathrm{HS},R)}^2$, respectively, by
integrating the bounds for each time. These are bounded linear maps
on the original probability space. Passing weakly in the integral form of \eqref{sgl:eq:gal} therefore gives
\begin{equation}\label{sgl:eq:weakint}
 \widetilde X(t)=x_0+\int_0^tY(s)\SGLdiff s+\int_0^t Z(s)\SGLdiff\mathcal{W}(s)
 \quad\text{in }\mathcal{Y},\qquad \widetilde X=x\quad
   (\mathbb{P}\otimes\SGLdiff t)\text{-a.e.}
\end{equation}
Here the right side defines a continuous adapted $\mathcal{Y}$-valued
version. The stochastic integral still uses the original $\mathcal{W}$.

\SGLproofstep{2}{Continuous pivot trace and variational It\^o identity}

Apply $J_m$ to \eqref{sgl:eq:weakint}. The projection $\mathcal{Y}\to J_m\mathcal{X}$
is bounded for each $m$, so the result is a continuous
finite-dimensional semimartingale. With $J_{mn}=J_m-J_n$,
let $d=J_{mn}\widetilde X$. Its finite-dimensional energy formula
uses drift $J_{mn}Y$ and diffusion $J_{mn}Z$. In expectation
the absolute drift integral is bounded by
\[
 C\big\|J_{mn}Y\big\|_{L^2(\Omega,t;\mathcal{Y})}
   \big\|J_{mn}x\big\|_{L^2(\Omega,t;\mathcal{D})}
\]
by \eqref{sgl:eq:duality} and the almost-everywhere equality in
\eqref{sgl:eq:weakint}. BDG and Young bound the expected martingale
supremum by
$\frac12\mathbb{E}\sup_{t\le t_*}\SGLnorm{d(t)}{R}^2
 +C\mathbb{E}\int_0^{t_*}\SGLnorm{J_{mn}Z}{\mathrm{HS},R}^2\SGLdiff s$.
These estimates can first be applied with a stop, and each
projected process in fact already has a square-integrable
supremum since its finite-dimensional drift and diffusion are
square integrable. Strong convergence of the projections
and spectral dominated convergence make these bounds, apart
from the absorbed term, and $\mathbb{E}\SGLnorm{J_{mn}x_0}{R}^2$,
tend to zero. Thus $J_m\widetilde X$ is Cauchy in
$L^2(\Omega;C([0,t_*];\mathcal{H}_R))$.

{\color{black}Its limit} $X$ is adapted and agrees with $\widetilde X$ at all
times almost surely. Indeed, along a subsequence the convergence
holds uniformly in $\mathcal{H}_R$ almost surely, whereas
$J_m\widetilde X\to\widetilde X$ uniformly in $\mathcal{Y}$
on each continuous path by strong convergence and compactness
of the image of that path. In particular
\[
 X\in L^2(\Omega;C([0,t_*];\mathcal{H}_R))\cap L^2(\Omega\times(0,t_*);\mathcal{D}).
\]

The energy identities for $J_m X$ converge to
\begin{equation}\label{sgl:eq:varito}
 \SGLnorm{X(t)}{R}^2=\SGLnorm{x_0}{R}^2+
 \int_0^t\bigl(2\SGLpair{\SGLdualembed  Y}{X}+\SGLnorm{Z}{\mathrm{HS},R}^2\bigr)\SGLdiff s
 +2\int_0^t(X,Z\SGLdiff\mathcal{W})_R .
\end{equation}
For the drift, use \eqref{sgl:eq:proj}, strong convergence of
$J_m X$ in $L^2(\Omega,t;\mathcal{D})$ and Cauchy--Schwarz, yielding
convergence in $L^1$ uniformly in the integration endpoint.
The trace term converges in the same sense by the
$L^2$-convergence of $J_mZ$. For the martingale note that
{\color{black}
\[
 (J_m Z)^*J_m X=Z^*J_m X.
\]}
Its difference from $Z^* X$ has squared time integral bounded
by $\sup_{t\le t_*}\SGLnorm{(J_m-I)X(t)}{R}^2
 \int_0^{t_*}\SGLnorm{Z}{\mathrm{HS},R}^2\SGLdiff s$, which tends to zero
almost surely by path compactness. {We apply the $L^2$ maximal
inequality up to the first time the integrated squared norm reaches a
fixed small level. This gives convergence of the martingales uniformly in}
probability. This proves \eqref{sgl:eq:varito} for all times on a
single event by continuity and passage along a subsequence.
The martingale in \eqref{sgl:eq:varito} has integrable supremum
by BDG and
\[
 \mathbb{E}\bigg(\int_0^{t_*}\SGLnorm{X}{R}^2\SGLnorm{Z}{\mathrm{HS},R}^2\SGLdiff s\bigg)^{1/2}
 \le
 \big(\mathbb{E}\sup_{t\le t_*}\SGLnorm{X(t)}{R}^2\big)^{1/2}
 \bigg(\mathbb{E}\int_0^{t_*}\SGLnorm{Z}{\mathrm{HS},R}^2\SGLdiff s\bigg)^{1/2}.
\]
The same argument applies after multiplication of the integrand
by any adapted continuous weight taking values in $[0,1]$.

{\color{black}More generally, if a sequence} of progressive integrands has squared
Hilbert--Schmidt norm integrals tending to zero in probability, its
stochastic integrals converge uniformly in probability. For a time
horizon $t_*$, stop at the first time the squared norm integral
reaches $\eta>0$. The probability of a supremum larger than
$\delta>0$ is bounded by the probability that the total integral
reaches $\eta$ plus $4\eta/\delta^2$ by the $L^2$ maximal inequality.
Take the sequence limit and then let $\eta\downarrow0$.

{\color{black}The
projected energy argument also applies} to a difference of
two variational processes. {If the difference is only locally
square integrable, one first localizes} the pivot suprema, the time horizon and the accumulated squared
norms of the two states, drifts and diffusions, and then uses
the same convergence argument.

\SGLproofstep{3}{Identification of the drift and diffusion}

We use the weighted comparison argument of
Liu and R\"ockner \cite{LRlocal}. Take any progressively measurable
$\phi\in L^2(\Omega\times(0,t_*);\mathcal{D})$ with
$\mathbb{E}\operatorname*{ess\,sup}_{s\le t_*}\SGLnorm{\phi(s)}{R}^2<\infty$.
Let $\kappa=C(1+\SGLnorm{\phi}{\mathcal{D}}^2)$ use the constant from
\eqref{sgl:eq:localmon}, and set $a(t)=\exp(-\int_0^t\kappa\SGLdiff s)$.
Then $0<a\le1$ and $\int_0^{t_*}a\kappa\SGLdiff s\le1$ pathwise.
Since $J_m$ is pivot orthogonal, the one-sided bound implies
\begin{equation}\label{sgl:eq:weightpoint}
\begin{aligned}
&2\SGLpair{\SGLdualembed  Y_m}{x_m}+\SGLnorm{Z_m}{\mathrm{HS},R}^2-\kappa\SGLnorm{x_m}{R}^2\\
&\qquad\le 2\SGLpair{\SGLdualembed  Y_m}{\phi}
       +2\SGLpair{\SGLdualembed  f_R(\phi)}{x_m-\phi}
       +2(Z_m,J_mG(\phi))_{\mathrm{HS},R}\\
&\qquad\quad-\SGLnorm{J_mG(\phi)}{\mathrm{HS},R}^2
       -2\kappa(x_m,\phi)_R+\kappa\SGLnorm{\phi}{R}^2 .
\end{aligned}
\end{equation}
Indeed the starting expression is
{\color{black}
\[
 2\langle j(Y_m-f_R(\phi)),x_m-\phi\rangle +\|Z_m-J_mG(\phi)\|_{\mathrm{HS},R}^2 -\kappa\|x_m-\phi\|_R^2.
\]}
The squared difference of the projected diffusions is at most
the same squared difference before projection. Thus
\eqref{sgl:eq:localmon} bounds the expression by
$-c\|x_m-\phi\|_{\mathcal D}^2$. Drop this nonpositive term and
expand the squares. The terms $\SGLpair{\SGLdualembed Y_m}{\phi}$ on the
right use the unprojected drifts. On the left the energy
pairing with $x_m$ equals that of $\SGLdualembed J_mY_m$ by
\eqref{sgl:eq:proj}.

Multiply \eqref{sgl:eq:weightpoint} by $a$. By the product rule
for $a\SGLnorm{x_m}{R}^2$, taking expectation and integrating
the observation time $t$ from $0$ to $t_*$ bounds
$\mathbb{E}\int_0^{t_*}a(t)\SGLnorm{x_m(t)}{R}^2\SGLdiff t
 -t_*\mathbb{E}\SGLnorm{J_mx_0}{R}^2$
by the expectation of the right side integrated with factor
$(t_*-s)a(s)$. The weighted martingale has zero expectation
by the preceding BDG argument and \eqref{sgl:eq:mom}.
Multiplication by $a^{1/2}$ is bounded on $L^2$ of the
pivot, so the limit energy is at most the lower limit of
these left sides. Each term on the right passes to the weak
limit using an $L^2$ test process, except the mixed term
with $\kappa$, which is handled as follows.

{\color{black}Replacing}
$\kappa$ by $\kappa\mathbf{1}_{\{\kappa\le N\}}$ in that mixed
term alone makes its coefficient an $L^2$ pivot-valued
test process. The discarded integrals are bounded uniformly
in $m$ by
\[
 C\big(\mathbb{E}\sup_{s\le t_*}\SGLnorm{x_m(s)}{R}^2\big)^{1/2}
 \bigg[\mathbb{E}\bigg(
    \operatorname*{ess\,sup}_{s\le t_*}\SGLnorm{\phi(s)}{R}^{2}
    \bigg(\int_0^{t_*} a\kappa\mathbf{1}_{\{\kappa>N\}}\SGLdiff s\bigg)^2
          \bigg)\bigg]^{1/2}.
\]
The integral in parentheses tends to zero pathwise and is
at most one. Dominated convergence removes the truncation,
also for $X$ in place of $x_m$.
The term with $J_mG(\phi)$ uses its strong $L^2$
convergence and $Z_m\rightharpoonup Z$.
The remaining positive term $a\kappa\SGLnorm{\phi}{R}^2$
is integrable by the pathwise integral bound on $a\kappa$.

The product rule in \eqref{sgl:eq:varito} gives the drift of
$a\|X\|_R^2$ as
{\color{black}
\[
 a(2\langle jY,X\rangle+\|Z\|_{\mathrm{HS},R}^2-\kappa\|X\|_R^2).
\]}
The additional term is integrable since
$\int a\kappa\,\mathrm ds\le1$ and $X$ has an integrable squared
pivot supremum. Integrate this identity over observation time,
take expectation and subtract the limit of the right side of
\eqref{sgl:eq:weightpoint}. The pairings reduce to the drift
difference and the two square expansions give
\begin{equation}\label{sgl:eq:minty}
 \begin{aligned}
 &\mathbb{E}\int_0^{t_*}(t_*-s)a(s)
 \Big(2\SGLpair{\SGLdualembed (Y-f_R(\phi))}{X-\phi}\\
 &\qquad\qquad
     +\SGLnorm{Z-G(\phi)}{\mathrm{HS},R}^2-\kappa\SGLnorm{X-\phi}{R}^2\Big)\SGLdiff s \le0 .
 \end{aligned}
\end{equation}
The tests can now use $X$, because its required pivot
regularity was obtained directly from \eqref{sgl:eq:weakint}.
For $\phi=X$, the weight is positive for $s<t_*$,
so $Z=G(X)$ almost everywhere.

{\color{black}Take}
$\phi=X-\delta\psi v$, where $v\in\mathcal{D}$ is deterministic,
$\psi$ is a bounded progressive real process, and $0<\delta\le1$.
Drop the nonnegative diffusion term and divide by $2\delta$.
The term with $\kappa$ then has absolute value at most
$\tfrac12\delta t_*\|\psi\|_\infty^2\|v\|_R^2$ since
$\int a\kappa\SGLdiff s\le1$.
The weights $a_\delta$ converge uniformly in time pathwise
to $a_X=\exp(-C\int_0^\cdot(1+\SGLnorm{X}{\mathcal{D}}^2)\SGLdiff s)$.
Indeed the difference of the integrated coefficients is bounded
by $C\delta\int_0^{t_*}(\SGLnorm{X}{\mathcal{D}}+\delta)\SGLdiff s$, with
a constant depending on $\psi,v$.
The continuous drift map and its linear growth give convergence
of the paired drift integrals by dominated convergence, using
$C(1+\SGLnorm{X}{\mathcal{D}}+\SGLnorm{Y}{\mathcal{Y}})$ as an integrable bound.
Both signs of $\psi$ give
\[
 \mathbb{E}\int_0^{t_*}(t_*-s)a_X(s)\psi(s)
         \SGLpair{\SGLdualembed (Y-f_R(X))}{v}\SGLdiff s=0 .
\]
Indicators of progressive measurable sets and positivity
of the weight give the almost-everywhere equality for each
$v$. A countable dense set of tests in the separable space
$\mathcal{D}$ and injectivity of $\SGLdualembed$ yield $Y=f_R(X)$.
Thus \eqref{sgl:eq:weakint} is the truncated equation in $\mathcal{Y}$
on the prescribed basis, for all times simultaneously.

\SGLproofstep{4}{Pathwise uniqueness and convergence of the original sequence}

For two truncated solutions in $C_t\mathcal{X}\cap L^2_t\mathcal{D}$, the
energy identity for their difference and \eqref{sgl:eq:localmon}
with comparison state $Y_2$ allow multiplication by
$\exp(-C\int_0^\cdot(1+\SGLnorm{Y_2}{\mathcal{D}}^2)\SGLdiff s)$.
Writing $U=Y_1-Y_2$ and $a$ for the exponential, the product
rule gives
\[
 \SGLdiff(a\|U\|_R^2)+ca\|U\|_{\mathcal D}^2\SGLdiff t
 \le 2a(U,(G(Y_1)-G(Y_2))\SGLdiff\mathcal W)_R .
\]
{\color{black}Stop the martingale when its bracket reaches
a fixed level, capped at the common endpoint. On any
$\mathcal F_0$-event $E$ where the data agree, its stopped increment
has zero expectation after multiplication by $\mathbf 1_E$.
The integrated inequality therefore forces the nonnegative stopped
difference energy to vanish on $E$. The bracket is finite on each
common closed interval by pivot continuity and diffusion growth.
Remove the stops and use a countable dense set and continuity to
include the closed endpoint. In particular the solutions on
deterministic horizons are compatible.}

For convergence in probability take $d_m=x_m-J_mX$,
$r_m=f_R(J_mX)-f_R(X)$ and $h_m=G(J_mX)-G(X)$.
The spectral bounds, continuity and growth give
\begin{equation}\label{sgl:eq:residual}
 \mathbb{E}\int_0^{t_*}\bigl(\SGLnorm{r_m}{\mathcal{Y}}^2+\SGLnorm{h_m}{\mathrm{HS},R}^2\bigr)\SGLdiff s
   \longrightarrow0 .
\end{equation}
In fact $J_mX\to X$ almost everywhere in $\mathcal{D}$;
the two terms have an integrable dominating function
$C(1+\SGLnorm{X}{\mathcal{D}}^2+\SGLnorm{X}{R}^2)$.
In the finite-dimensional equation for $d_m$ compare
$x_m$ and $J_mX$ in \eqref{sgl:eq:localmon}. The drift
residual is bounded by
{\color{black}
\[
 2|\SGLpair{\SGLdualembed r_m}{d_m}| \le\frac c2\SGLnorm{d_m}{\mathcal{D}}^2+C\SGLnorm{r_m}{\mathcal{Y}}^2.
\]}
The diffusion has the form $J_m(\Delta G_m+h_m)$
with $\Delta G_m=G(x_m)-G(J_mX)$.
The two residual terms in its squared norm are bounded by
$C(\SGLnorm{d_m}{R}^2+\SGLnorm{h_m}{\mathrm{HS},R}^2)$,
using global pivot Lipschitz continuity and Young's inequality.
The comparison coefficient $C(1+\SGLnorm{J_mX}{\mathcal{D}}^2)$
and the extra pivot term are bounded by
$C'(1+\SGLnorm{X}{\mathcal{D}}^2)$, uniformly in $m$.
Use $a_X$ with this enlarged constant in the energy
inequality. The weighted martingale supremum is bounded in
expectation by
\[
 \tfrac12\mathbb{E}\sup_{s\le t} a_X(s)\SGLnorm{d_m(s)}{R}^2
 +C\mathbb{E}\int_0^t a_X(s)
          \bigl(\SGLnorm{d_m}{R}^2+\SGLnorm{h_m}{\mathrm{HS},R}^2\bigr)\SGLdiff s .
\]
This follows from the squared bracket bound
$C a_X^2\SGLnorm{d_m}{R}^2
(\SGLnorm{d_m}{R}^2+\SGLnorm{h_m}{\mathrm{HS},R}^2)$ and Young's inequality.
Gronwall and the zero initial difference give
\begin{equation}\label{sgl:eq:strongproj}
\begin{aligned}
&\mathbb{E}\sup_{s\le t_*}a_X(s)\SGLnorm{d_m(s)}{R}^2
 +\mathbb{E}\int_0^{t_*}a_X\SGLnorm{d_m}{\mathcal{D}}^2\SGLdiff s\\
&\hspace{1em}\le C_{\varepsilon,R,t_*}\mathbb{E}\int_0^{t_*}
                  \bigl(\SGLnorm{r_m}{\mathcal{Y}}^2+\SGLnorm{h_m}{\mathrm{HS},R}^2\bigr)\SGLdiff s .
\end{aligned}
\end{equation}
For fixed domain, density, and noise coefficients, this constant is
independent of $m$. {One first works up to the exit times for finite localization
bounds and then uses Fatou's lemma to pass to the stated interval.}
Since $a_X(t_*)>0$ almost surely, on
$\{a_X(t_*)\ge1/N\}$ the unweighted norms are bounded
by $N$ times their weighted squares.

{\color{black}Markov's inequality},
\eqref{sgl:eq:residual} and then $N\to\infty$ give convergence in
probability of $d_m$ in $C_t\mathcal{X}\cap L^2_t\mathcal{D}$.

{\color{black}Finally,}
$J_mX\to X$ uniformly along each continuous pivot path and
in $L^2_t\mathcal{D}$ almost surely by the spectral bounds.
This proves convergence of the full sequence on the
original noise space for each truncated equation. It also implies
strong convergence in probability of the coefficients in their
time-integrated norms. Indeed, \eqref{sgl:eq:drift-strong-diff} gives
\[
 \begin{aligned}
 &\|f_R(x_m)-f_R(X)\|_{L^2_t\mathcal Y}
 \le C\|x_m-X\|_{L^2_t\mathcal D}\\
 &\qquad+C\big(t_*^{1/2}+\|X\|_{L^2_t\mathcal D}\big)
                 \|x_m-X\|_{C_t\mathcal X}.
 \end{aligned}
\]
Since $\|X\|_{L^2_t\mathcal D}$ is finite almost surely,
the right side tends to zero in probability by first restricting
to $\{\|X\|_{L^2_t\mathcal D}\le N\}$ and then letting $N\to\infty$.
The projected drifts obey the same convergence by adding
$(J_m-I)f_R(X)$, which tends to zero pathwise in $L^2_t\mathcal Y$
by dominated convergence.

{\color{black}For the diffusions use} the pivot
Lipschitz bound on $J_m(G(x_m)-G(X))$. For the remainder
$(J_m-I)G(X)$ apply Parseval in the noise basis and use
boundedness and strong convergence of $J_m$ in the pivot.
This yields pathwise convergence of the remainder in
$L^2_t\mathrm{HS}(K_\oplus,\mathcal H_R)$ by dominated convergence.
Cauchy--Schwarz and the stochastic maximal inequality with the
preceding localization argument give uniform convergence in
probability of the time integrals in $\mathcal Y$ and of the
stochastic integrals in $\mathcal H_R$, respectively.

\SGLproofstep{5}{Local strong solutions and common endpoints}

For the local physical equation apply the truncated construction with $t_*=1$ and choose $R$
strictly larger than an almost sure upper bound of $\SGLnorm{x_0}{\mathcal{X}}$.
Let $\rho$ be the first time the continuous truncated solution
reaches the closed complement of the open $\mathcal{X}$-ball,
capped at $1$. It is a stopping time by adaptedness and
continuity, and is strictly positive because the initial point
is in the interior. On $[0,\rho]$ the coefficients agree with
the physical coefficients, by \eqref{sgl:eq:coefftr} and continuity
at the exit. The projected integral identities hold in $\mathcal{Y}$
for all times on one event of probability one, and the path
and integral norms give
{\color{black}
\[
 C([0,\rho];\mathcal{X})\cap L^2(0,\rho;\mathcal{D}).
\]}
The trace conditions $v=0$, $\partial_\nu u=0$ hold throughout
by membership in $\mathcal{X}$.

The physical velocity drift before projection is
{\color{black}
\[
 F_v=\Delta v-(v\cdot\nabla)v
       -\partial_j(\nabla u^k W_{p_j^k}(u,\nabla u)).
\]}
The preceding estimates make $F_v$ square integrable in
$L^2(U)$ in time. In the Helmholtz decomposition of
$F_v$, take the mean-zero pressure with
$\nabla P=-(I-\Pi)F_v$, which gives the $+\nabla P$
convention in \eqref{1.1}. The $H$-valued stochastic
integral is unaffected.

For two physical solutions with the same datum, stop at the
smaller of their closed endpoints and their first exits from an
$\mathcal{X}$-ball of radius $R$. On an initial event where their
datum is interior, the stopped equations agree with the
same truncated equation up to that stop. In applying
\eqref{sgl:eq:localmon} one further stops the accumulated $\mathcal{D}$-norms
and the martingale as in the truncated uniqueness proof.
The weighted difference is zero on the initial event, including
{the endpoint of the localized interval} by continuity.

{\color{black}Remove these bounds}
and take $R\to\infty$ along the positive integers. On each
common closed piece the continuous $\mathcal{X}$-paths are bounded
and the square $\mathcal{D}$-norms are time integrable, so this gives
indistinguishability at all times of the piece. Exhaustion by
closed pieces gives uniqueness on the common lifetime.
This proves Proposition~\ref{prop:local-construction}, including
eventwise uniqueness on initial events.

\end{proof}

\subsection{Convergence on closed stochastic intervals}

Let $X$ be a physical solution from time zero and $\vartheta$
an almost surely finite endpoint of one of its closed intervals.
For each $R>1$, use the spectral spaces chosen for radius $R$ in
Section~3 and write their projections $J_{m,R}$.

{\color{black}Let $x_{m,R}^{\rm phys}$}
be the maximal finite-dimensional solution of the physical projected
equation with initial value $J_{m,R}x_0$, and write $\zeta_{m,R}$ for
its lifetime. Its construction uses the finite-dimensional localization
of Section~3, with a countable initial partition for unbounded data.
On $\{\zeta_{m,R}>\vartheta\}$ put
\[
 D_{m,R}=\|x_{m,R}^{\rm phys}-X\|_{C([0,\vartheta];\mathcal X)}
          +\|x_{m,R}^{\rm phys}-X\|_{L^2(0,\vartheta;\mathcal D)},
\]
and set $D_{m,R}=\infty$ on the complementary event.
For integers $R>1$ and $N\ge1$ let
\[
 E_{R,N}=\{\vartheta\le N,\ 
                   \sup_{s\le\vartheta}\|X(s)\|_\mathcal X<R-1\}.
\]
For each fixed $R,N$ and $\delta>0$ one has
\begin{equation}\label{sgl:eq:random-convergence}
 \lim_{m\to\infty}\mathbb P(E_{R,N}\cap\{D_{m,R}>\delta\})=0 .
\end{equation}
{\color{black}Use the cutoff of radius $R$ on $[0,N+1]$ with
datum $\mathbf 1_{\{\|x_0\|_{\mathcal X}\le R-1\}}x_0$. On
$E_{R,N}$ the truncated limit agrees with $X$ through $\vartheta$:
comparison up to its first radius-$R$ exit precludes such an exit
through $\vartheta$, since the common path has norm below $R-1$.

By deterministic-horizon convergence, the probability that the
truncated mode solution deviates from the truncated limit by at
least $1/2$ in the supremum $\mathcal X$-norm tends to zero.
Off this exceptional event, on $E_{R,N}$ the mode solution stays
inside the radius-$R$ ball through $\vartheta$. It agrees there
with $x_{m,R}^{\rm phys}$ by finite-dimensional uniqueness, and
its capped first exit lies strictly after $\vartheta$. Thus
$\zeta_{m,R}>\vartheta$, and the deterministic-horizon norm bound
gives \eqref{sgl:eq:random-convergence}.

On the same events the integrands agree through $\vartheta$.
The localized isometry and continuity give equality of the
stopped stochastic integrals; time integration gives the drift
identity. Evaluating the deterministic-horizon convergence at
$s\wedge\vartheta$ proves uniform convergence in probability of
the corresponding physical integrals on $E_{R,N}$.}

The events $E_{R,N}$ exhaust almost all paths as $R,N\to\infty$.
Consequently \eqref{sgl:eq:random-convergence} gives convergence
in probability with the order
{\color{black}
\[
 \lim_{R\to\infty}\limsup_{m\to\infty},
\]}
by first taking $N=R$ and bounding the failure probability outside
$E_{R,R}$ by $\mathbb P(E_{R,R}^{\rm c})$. The order records that
the adapted director basis is chosen separately for each radius $R$.
This applies in particular to every announcing closed interval of
the maximal solution constructed below.

\subsection{A lower-order difference estimate}

The zeroth-order difference pairing can also be verified directly in
physical $L^2$ on an $H^2$ ball. Write $d=u_1-u_2$. From the displayed
expansion of $H$, the absolute value of its elastic difference paired
with $d$ is bounded by $C_R$ times
\[
\begin{aligned}
&\|d\|_2\|D^2d\|_2+\|D^2u_2\|_2\|d\|_4^2\\
 &\quad+(\|\nabla u_1\|_6+\|\nabla u_2\|_6)\|d\|_3\|\nabla d\|_2
       +\|\nabla u_2\|_6^2\|d\|_3^2 .
\end{aligned}
\]
Indeed these four terms arise by subtracting the differentiated
states and then their coefficients in the two elastic terms, using
H\"older's inequality. Adding the locally Lipschitz penalty and using
$H^1\hookrightarrow L^3\cap L^4$ gives, for every $\eta>0$,
\[
 |(d,H(u_1,\nabla u_1)-H(u_2,\nabla u_2))_2|
 \le\eta\|D^2d\|_2^2+C_{R,\varepsilon,\eta}\|d\|_{H^1}^2 .
\]
This estimate requires no integration by parts. The principal dissipation
in the uniqueness argument above comes from the adapted energy.

\subsection{Extension and maximal existence}
\label{subsec:conditional-continuation}

We use the spaces $\mathcal X,\mathcal D,\mathcal Y$ and the spectral
norms defined above, with $A=-\Pi\Delta$ and $B=I-\Delta_N$.

{\color{black}For use on stochastic intervals} we record how to choose representatives.
Let a stopped path be continuous and adapted in $\mathcal X$.
Fix any one of the adapted spectral systems. Each $J_m X$ is then progressively measurable as a
$\mathcal D$-valued path. The set where this sequence is Cauchy in
$\mathcal D$ is progressive by the countable Cauchy criterion.
Define the $\mathcal D$-valued representative by
{\color{black}
\[
 X_{\mathcal D}(t,\omega)=
 \begin{cases}
 \lim_{m\to\infty}J_mX(t,\omega)\text{ in }\mathcal D,
     & (J_mX(t,\omega))_m\text{ is Cauchy in }\mathcal D,\\
 0, &\text{otherwise}.
 \end{cases}
\]}
By the spectral approximation in both spaces and the continuous
embedding $\mathcal D\hookrightarrow\mathcal X$, this is the same state
at every point where the $\mathcal X$-valued path lies in
$\mathcal D$. It therefore agrees with the path almost everywhere
on the closed interval when the latter has finite integrated
$\mathcal D$ norm.

{\color{black}For an exhaustion by closed intervals},
paste by taking each representative on the portion not already
covered, intersected with the preterminal interval. These
portions are progressive because the indicators of
$\{t\le\rho_k\}$ and $\{t<\sigma\}$ are adapted and have,
respectively, left-continuous and right-continuous paths.
The pasted representatives agree on overlaps almost everywhere.
In particular the norms used for the accumulated integrals
and the values of the drift are progressively measurable.

We first estimate the drift and noise on bounded subsets of $\mathcal X$.
\begin{lemma}\label{lem:local-drift}
Write the projected It\^o system as
$dX=f_\varepsilon(X)\,dt+G(X)\,d\mathcal W$, where
$\mathcal W=(\mathcal W_1,\mathcal W_2)$ is cylindrical on
$K\oplus\mathbb R$. For $X\in\mathcal D$ with
$\|X\|_{\mathcal X}\le R$,
\begin{equation}\label{eq:local-drift-bound}
 \|f_\varepsilon(X)\|_{\mathcal Y}
 \le C_{\varepsilon,R}(1+\|X\|_{\mathcal D}),\qquad
 \|G(X)\|_{\mathcal J_2(K\oplus\mathbb R,\mathcal X)}\le C_R.
\end{equation}
\end{lemma}
\begin{proof}
{\color{black}If $\|X\|_{\mathcal X}\le R$, then $q_X=X$.
Thus $f_\varepsilon(X)=f_R(X)$ by \eqref{sgl:eq:coefftr}, and
\eqref{sgl:eq:growth} gives the drift bound. The diffusion growth
bound in the proof of Lemma~\ref{lem:radial-LM} gives the second
estimate, by equivalence of the radius-$R$ pivot norm and the
$\mathcal X$-norm on this ball.}
\end{proof}

A bound on the solution norm at a finite stopping time yields both
a strong terminal value and finite accumulated dissipation.

\begin{lemma}\label{lem:terminal-trace}
Let $\sigma$ be a finite stopping time and let $X$ be a local strong
solution with initial datum $x_0$ on $[0,\sigma)$. Suppose
\begin{equation}\label{eq:finite-pivot-control}
 \sup_{0\le t<\sigma}\|X(t)\|_{\mathcal X}<\infty
 \qquad\text{almost surely on }\{\sigma>0\}.
\end{equation}
Then $\int_0^\sigma\|X(t)\|_{\mathcal D}^2\,dt<\infty$ almost surely,
and $X$ has a strong $\mathcal X$-valued limit $X_\sigma$ at $\sigma$
on $\{\sigma>0\}$. With $X_\sigma=x_0$ on $\{\sigma=0\}$, this value
is $\mathcal F_\sigma$-measurable, preserves the boundary conditions
and satisfies the integral identities in $\mathcal Y$ at $\sigma$.
\end{lemma}

\begin{proof}

Let $[0,\rho_k]$ be the closed intervals exhausting $[0,\sigma)$
on $\{\sigma>0\}$ as in Definition~\ref{def:local-strong}.
On $\{\sigma=0\}$, take $\rho_k=0$ and each stopped path equal to
$x_0$. Both the event and the initial datum are
$\mathcal F_0$-measurable, so this convention preserves adaptedness.
The integrals at $\sigma=0$ are zero.

{\color{black}For positive integers} $j,R,N$, set
$E_j^0=\{\SGLnorm{x_0}{\mathcal{X}}\le j\}$ and let $X^{j,R}$ be the
radius-$R$ truncated solution on $[0,N]$ with datum
$\mathbf{1}_{E_j^0}x_0$. The construction in Section~4 gives
{\color{black}
\[
 X^{j,R}\in C([0,N];\mathcal X)\cap L^2(0,N;\mathcal D)
\]}
almost surely.

Let $\gamma_{R,k}$ be the first time the physical path on $[0,\rho_k]$
has $\mathcal X$-norm at least $R$, and $\gamma_R^{j,R}$ the analogous
exit on $[0,N]$ for $X^{j,R}$. The value is $+\infty$ if the
corresponding set is empty. These are stopping times by continuity
and adaptedness of the stopped paths.

On the initial event $E_j^0\cap\{\|x_0\|_{\mathcal X}<R\}$, the two
solutions have the same initial state. Until
{\color{black}
\[
 \rho_k\wedge N\wedge\gamma_{R,k}\wedge\gamma_R^{j,R},
\]}
their
equations have the same truncated coefficients. The eventwise
uniqueness argument gives equality through this closed endpoint.
Take the intersection of the probability-one comparison events
over the countably many $j,R,N,k$.

Consider
\[
 B_{j,R,N}=E_j^0\cap
   \{0<\sigma\le N,\ \sup_{s<\sigma}\SGLnorm{X(s)}{\mathcal{X}}<R\}.
\]

{\color{black}On this event} the initial datum is in the open ball, and
$\gamma_{R,k}=+\infty$ on every closed piece. If $\gamma_R^{j,R}<\sigma$,
some $\rho_k$ reaches $\gamma_R^{j,R}$. Equality through the comparison
endpoint would then give $\|X(\gamma_R^{j,R})\|_{\mathcal X}=R$,
contradicting the definition of the event. Thus
$\gamma_R^{j,R}\ge\sigma$ there. Comparison on the exhausting pieces
gives $X(s)=X^{j,R}(s)$ for every $s<\sigma$ on $B_{j,R,N}$.
In particular $X^{j,R}(\sigma\wedge N)$ is the strong terminal limit
on that event.

On each exhausting piece both paths are $\mathcal D$-valued for
almost every time. Equality in $\mathcal X$ at such times implies
equality in $\mathcal D$ by injectivity of its embedding into
$\mathcal X$. Letting the piece endpoints increase to $\sigma$ and
using monotone convergence gives, on $B_{j,R,N}$,
\[
 \int_0^\sigma\|X(s)\|_{\mathcal D}^2\SGLdiff s
 =\int_0^\sigma\|X^{j,R}(s)\|_{\mathcal D}^2\SGLdiff s
 \le \int_0^N\|X^{j,R}(s)\|_{\mathcal D}^2\SGLdiff s<\infty .
\]

{\color{black}By \eqref{eq:finite-pivot-control} and the
finiteness of $\sigma$, the countable family $B_{j,R,N}$ covers
$\{\sigma>0\}$ up to a null set. The preceding comparisons give
finite dissipation and a strong terminal limit there. In particular
$X(\rho_k)\to X_\sigma$ in $\mathcal X$ almost surely, with value
$x_0$ on $\{\sigma=0\}$ by the convention above. Since
$X(\rho_k)$ is $\mathcal F_{\rho_k}$-measurable and
$\rho_k\le\sigma$, the limit is $\mathcal F_\sigma$-measurable.
Membership in $\mathcal X$ preserves the trace conditions.}

The supremum and dissipation bounds, together with the local
estimate \eqref{eq:local-drift-bound}, give, almost surely,
{\color{black}
\[
 \int_0^\sigma
   \bigl(\|f_\varepsilon(X(s))\|_{\mathcal Y}^2
    +\|G(X(s))\|_{\mathcal J_2(K_\oplus,\mathcal X)}^2\bigr)
 \,\mathrm ds <\infty .
\]}
Extend the drift and diffusion by zero for $s\ge\sigma$.
They have progressive representatives, obtained on each
closed piece and pasted along the exhaustion. The drift
integrals are continuous through $\sigma$ in $\mathcal{Y}$.

{\color{black}For the stochastic integral,} localize the accumulated squared
norm and time, construct the corresponding square-integrable
stochastic integrals, and agree on overlaps by the isometry.
The resulting integral is continuous through $\sigma$
in $\mathcal{X}$, hence also in $\mathcal{Y}$. Passing to $\sigma$ in
the identities on the closed pieces yields the identity at
$\sigma$.

\end{proof}

\begin{proof}[Proof of Theorem~\ref{thm:existence}]

\SGLproofstep{1}{Restart at a stopping time}
Let $\theta$ be an almost surely finite stopping time and
$\xi$ an $\mathcal{F}_\theta$-measurable $\mathcal{X}$-valued datum. Use
$\mathcal{F}^\theta_t=\mathcal{F}_{\theta+t}$ and define the shifted
noise by coordinate increments. For $k\in K_\oplus$ use a continuous
version of $\mathcal W(\cdot)k$ and put
\[
 \mathcal W^\theta(t)k=\mathcal W(\theta+t)k-\mathcal W(\theta)k .
\]
{\color{black}The shifted filtration satisfies the usual
conditions by completeness and right continuity of stopping-time
sigma fields. The strong Markov property at $\theta+s$ for each
finite vector of orthonormal noise coordinates gives Gaussian
future increments independent of $\mathcal F_{\theta+s}$.
Thus $\mathcal W^\theta$ is cylindrical Wiener relative to
$(\mathcal F^\theta_t)$ and independent of $\mathcal F_\theta$.}

Partition by
{\color{black}
\[
 E_j=\{j-1\le\SGLnorm{\xi}{\mathcal{X}}<j\}\in\mathcal{F}_\theta
\]}
for integers $j\ge1$. Apply the local result at shifted time
zero with bounded datum $\mathbf{1}_{E_j}\xi$, and let $\eta_j$
be its positive duration, capped at $1$. Pasting on the
initial partition gives a shifted stopping time
$\eta=\sum_j\mathbf{1}_{E_j}\eta_j$, a continuous shifted solution
up to $\eta$, and $0<\eta\le1$.

{\color{black}To see that
$\widehat\theta=\theta+\eta$ is a stopping time, choose bounded
dyadic shifted stops $\eta_n\downarrow\eta$. For each value $s$ of $\eta_n$, $\{\eta_n=s\}\in\mathcal F_{\theta+s}$; thus
\[
 \{\theta+\eta_n\le t\}
 =\bigcup_s\bigl(\{\eta_n=s\}\cap\{\theta+s\le t\}\bigr)
 \in\mathcal F_t .
\]
Right continuity gives the claim for the limit. To recover
adaptedness, hold the shifted path constant after $\eta$.
On $\{\theta\le t\}$, approximate $t-\theta$ by dyadic times
from below. Each shifted path value selected at a dyadic time
$s$ is $\mathcal F_{\theta+s}$-measurable and $\theta+s\le t$
on its selection event. The finite sums are therefore
$\mathcal F_t$-measurable; continuity gives the original-time value.

The shifted elementary integrand $H_s\mathbf 1_{(s,t]}$ becomes
$H_s\mathbf 1_{(\theta+s,\theta+t]}$, which is predictable since
$H_s\in\mathcal F^\theta_s$. The defining stopped-integral rule
identifies the coordinate increments, and time translation
preserves the integrated squared norm. Approximation and the
It\^o isometry give the identity for square-integrable integrands:}

{\color{black}
\[
 \int_0^t G(s)\SGLdiff\mathcal W^\theta(s)
 =\int_\theta^{\theta+t}G(r-\theta)\SGLdiff\mathcal W(r).
\]}

For local integrands stop their integrated squared norms, and for the original-time
integrals also cap at deterministic times tending to infinity.
These localizations agree on intersections by the isometry.
Continuity then gives equality for all shifted integration times
on one probability-one event.
Time integration commutes with the shift by substitution.
Thus the pasting gives the original identities on
$[\theta,\widehat\theta]$, including the endpoint, and the
stated $\mathcal{X}$-continuity and $\mathcal{D}$-integrability.

{\color{black}To compare with a solution} $Y$ on an original-time closed interval
$[\theta,\rho]$, define $\eta_Y=\rho-\theta$. This is a shifted stopping
time because
{\color{black}
\[
 \{\eta_Y\le t\}=\{\rho\le\theta+t\}\in\mathcal F_{\theta+t}.
\]}
Extend the original stopped path by zero before $\theta$ and keep
it constant after $\rho$. Its terminal state is $\mathcal F_\rho$-measurable
by progressive evaluation on the closed interval. Thus the extension
is adapted and right-continuous. Evaluating this progressive process
at $\theta+t$ gives an $\mathcal F_{\theta+t}$-measurable value. The shifted stopped path is continuous in the shifted time,
including at zero and at $\eta_Y$, and its $\mathcal D$-integrability
agrees with the original one by substitution. The translated
integral identities follow from the same simple-integrand argument and
localization above, applied in the reverse direction. Consequently
the shifted uniqueness argument applies to any pair of original-time
solutions up to the smaller shifted duration. On an
$\mathcal F_\theta$-event where data agree, insert its indicator in
that argument. Returning to original time proves
Theorem~\ref{thm:existence}(ii), also for unbounded finite $\theta$ and
data with no moment assumption.

\SGLproofstep{2}{Extension at a finite stopping time}
Assume the supremum bound \eqref{eq:finite-pivot-control} at a
finite stopping time $\sigma$. Lemma~\ref{lem:terminal-trace}
gives the strong terminal value $X_\sigma$, the integral identities
up to $\sigma$, and finiteness of the preterminal $\mathcal D$ integral.

{\color{black}Apply Theorem~}\ref{thm:existence}(ii) to $X_\sigma$ at time $\sigma$.
The preterminal and restarted paths agree at $\sigma$.
Their $\mathcal D$ integrals add, and splitting the deterministic
and stochastic integrals at $\sigma$ gives the identities on the
pasted closed interval. This proves the extension assertion of
Theorem~\ref{thm:existence}(iii).

\SGLproofstep{3}{Construction of the maximal solution and blow-up alternative}

Fix the datum at zero and let $\mathfrak T$ be the collection
of bounded stopping times which are endpoints of physical
solutions on closed intervals in $C_t\mathcal{X}\cap L^2_t\mathcal{D}$.
It is nonempty by Theorem~\ref{thm:existence}(ii). For $\rho,\eta\in\mathfrak T$
the associated solutions coincide up to $\rho\wedge\eta$.
The pasted process has the path of the later solution on
$[0,\rho\vee\eta]$. With a superscript denoting stopping, it satisfies
{\color{black}
\[
 X^{\rho\vee\eta}=X^\rho+X^\eta-X^{\rho\wedge\eta},
\]}
where the last term denotes their common stopped path.

{\color{black}It is adapted, continuous} and square integrable in $\mathcal{D}$
there. In its stopped integral identities the indicators
of the two intervals add to that of their union plus that
of their common interval. The drifts and diffusions on the
common interval coincide. This proves the identities for the
pasting and $\rho\vee\eta\in\mathfrak T$.

{\color{black}Since $\mathfrak T$ is closed under pairwise
maxima, a sequence $\rho_k\in\mathfrak T$ increases to
$\tau^*=\operatorname{ess\,sup}\mathfrak T$. Restart at any
$\rho\in\mathfrak T$ from its $\mathcal F_\rho$-measurable terminal
value. Pasting the solutions at $\rho$ gives
$\widehat\rho\in\mathfrak T$ with
$\rho<\widehat\rho\le\rho+1$. Hence $\rho<\tau^*$ almost surely.
The compatible solutions on $[0,\rho_k]$ define the solution
on $[0,\tau^*)$, and the sequence announces its lifetime.}

Every closed piece of any competing solution, capped by a
deterministic time, has a bounded endpoint in $\mathfrak T$.
For such an endpoint $\rho$ the preceding strict inequality
implies
{\color{black}
\[
 \{\rho<\tau^*\}=\bigcup_k\{\rho\le\rho_k\}
\]}
up
to a null set. For each $k$, closed-interval uniqueness
compares the two paths on $[0,\rho\wedge\rho_k]$, including
its endpoint. Take the intersection of the probability-one
agreement events over $k$. On this joint event and
$\bigcup_k\{\rho\le\rho_k\}$, choose an index with $\rho\le\rho_k$.
The corresponding agreement interval then includes $\rho$.
Removing deterministic caps along the integers and taking a
countable exhaustion of the competing lifetime proves maximality
and uniqueness in Theorem~\ref{thm:existence}(i).

Finally, for $t<\tau^*$ let
\[
 K_X(t)=\sup_{0\le s\le t}\SGLnorm{X(s)}{\mathcal{X}}^2 .
\]
On every closed piece this process is continuous, adapted
and nondecreasing. For positive integers $n,N$, set
$L_n=K_X(0)+n$. Define
\begin{equation}\label{sgl:eq:lifestops}
 \sigma_k=\rho_k\wedge N\wedge
      \inf\{t\in[0,\rho_k]:K_X(t)\ge L_n\},
 \qquad \sigma=\lim_{k\to\infty}\sigma_k ,
\end{equation}
with empty infimum $+\infty$. Each stop is the cap of a
hitting time of the continuous stopped process with the
$\mathcal{F}_0$-measurable threshold $L_n$. The $\sigma_k$
are increasing because the paths agree on earlier pieces:
if a crossing occurs by $\rho_k$, then it is the same first
crossing on each later piece. If no crossing occurs by $\rho_k$,
the later crossing lies beyond $\rho_k$. The deterministic cap
preserves this order. The increasing limit $\sigma$ is a stopping
time bounded by $N$. For $t<\sigma$, choose $k$ with $t<\sigma_k$.
Then $K_X(t)<L_n$, so
{\color{black}
\[
 \sup_{0\le t<\sigma}K_X(t)\le L_n
\]}
almost surely on $\{\sigma>0\}$.

To apply Lemma~\ref{lem:terminal-trace}, we use closed intervals
strictly contained in $[0,\sigma)$. Put $\delta_k=1/(k+1)$ and define
\begin{equation}\label{sgl:eq:strict-lifestops}
 \beta_k=\rho_k\wedge(N-\delta_k)\wedge
       \inf\{t\in[0,\rho_k]:K_X(t)\ge L_n-\delta_k\}.
\end{equation}
The last term is a stopping time. Indeed its event of occurring by
$t$ is
{\color{black}
\[
 \{K_X(t\wedge\rho_k)\ge L_n-\delta_k\},
\]}
since the stopped
path is continuous and nondecreasing and the threshold is
$\mathcal F_0$-measurable. For $t<\beta_k$, both caps for $k+1$
exceed $t$, and the common stopped path has
$K_X(t)<L_n-\delta_k<L_n-\delta_{k+1}$. Thus $\beta_{k+1}>t$,
which gives $\beta_{k+1}\ge\beta_k$. Comparison of the caps and
thresholds gives $\beta_k\le\sigma_k\le\sigma$. The lifetime is
positive, so almost surely some $\rho_k>0$. Continuity at zero and
$K_X(0)<L_n-\delta_k$ then give $\beta_k>0$ for such a piece,
and hence $\sigma>0$.

The two endpoint cases give
{\color{black}
\[
 \begin{aligned}
 \sigma=\tau^*:\quad &\beta_k\le\rho_k<\sigma,\\
 \sigma=N:\quad &\beta_k\le N-\delta_k<\sigma.
 \end{aligned}
\]}

{\color{black}In the remaining case}
$\sigma<\min(N,\tau^*)$, some $\rho_j>\sigma$. The stop $\sigma_j$
must be the first $L_n$-crossing on that piece, since its other
two caps are strictly greater than $\sigma$. This crossing
persists on all later pieces, so its time is $\sigma$.
On every piece reaching $\sigma$, continuity and
$K_X(0)<L_n-\delta_k<L_n$ give a crossing of the reduced threshold
strictly before $\sigma$. A piece ending earlier already gives
$\beta_k<\sigma$. Thus $\beta_k<\sigma$ in every case.

For each $t<\sigma$, one has $K_X(t)<L_n$, and for all large $k$
one has $\rho_k>t$ and $N-\delta_k>t$. For sufficiently large $k$
also $K_X(t)<L_n-\delta_k$. Monotonicity and continuity of $K_X$
then imply $\beta_k>t$. Consequently
{\color{black}
\[
 \beta_k\uparrow\sigma
\]}
almost surely, and the restrictions to $[0,\beta_k]$ provide the
required closed exhaustion. The bound on $K_X$ verifies
\eqref{eq:finite-pivot-control} for this localization. The terminal
trace and restart argument then give a bounded endpoint
$\widehat\sigma\in\mathfrak T$ with
$\sigma<\widehat\sigma\le\tau^*$ almost surely.

{\color{black}On
$\{\tau^*\le N,\ K_X(\tau^*-)<L_n\}$} the threshold in
\eqref{sgl:eq:lifestops} is never reached before $\tau^*$, so
$\sigma=\tau^*$, contrary to that strict inequality.
Taking the countable union over $n,N$ shows
$K_X(\tau^*-) = \infty$ almost surely on $\{\tau^*<\infty\}$.
Equivalence of the original spectral and Sobolev norms gives
the blow-up criterion \eqref{eq:pivot-blowup}.

\end{proof}

\begin{remark}[Dependence on the penalty parameter]
{\color{black}Even spatially constant solutions can have a
fast initial layer. Set $S=h=0$, $v=0$ and $u_\varepsilon=a_\varepsilon e$,
where $|e|=1$ and $a_\varepsilon(0)=a_0\in(0,1)$. Then
\[
 a_\varepsilon'=\varepsilon^{-2}a_\varepsilon(1-a_\varepsilon^2),
 \qquad
 a_\varepsilon(t)=\bigl[1+(a_0^{-2}-1)e^{-2t/\varepsilon^2}\bigr]^{-1/2}.
\]
For each fixed $T>0$,
\[
 \begin{aligned}
 \int_0^T |a_\varepsilon'(t)|^2\SGLdiff t
 &=\varepsilon^{-2}\int_{a_0}^{a_\varepsilon(T)}
           a(1-a^2)\SGLdiff a,\\
 \int_{a_0}^{a_\varepsilon(T)}a(1-a^2)\SGLdiff a
 &\longrightarrow \tfrac14(1-a_0^2)^2>0 .
 \end{aligned}
\]
The squared $L^2(0,T;\mathcal Y)$ norm of the drift, $|U|$
times the time integral, diverges. Also $a_\varepsilon(t)\to1$
for $t>0$ while $a_\varepsilon(0)=a_0$, so convergence in
$C([0,T];\mathcal X)$ to a sphere-valued director fails for
these data. Section~4.1 concerns Galerkin convergence at fixed
$\varepsilon$.}

\end{remark}

{\color{black}\section*{Acknowledgment}
The authors thank Min-Chun Hong for discussions on the
G{\SGLring{a}}rding scheme and {\color{black}for introducing this
research topic to the first author}.}

\begin{Small}
				
                \end{Small}
\endgroup
\end{document}